\documentclass[11pt]{aart}

\usepackage[letterpaper, hmargin=1in, top=1in, bottom=1in, footskip=0.6in]{geometry}

\usepackage{titlesec}
\titleformat{\section}[block]{\filcenter\normalfont\bfseries\large}{\thesection.}{.5em}{}\titlespacing*{\section}{0pt}{2\baselineskip}{1\baselineskip}
\titleformat{\subsection}[runin]{\normalfont\bfseries}{\thesubsection.}{.4em}{}[.]\titlespacing{\subsection}{0pt}{2ex plus .1ex minus .2ex}{.8em}
\titleformat{\subsubsection}[runin]{\normalfont\itshape}{\thesubsubsection.}{.3em}{}[.]\titlespacing{\subsubsection}{0pt}{1ex plus .1ex minus .2ex}{.5em}
\titleformat{\paragraph}[runin]{\normalfont\itshape}{\theparagraph.}{.3em}{}[.]\titlespacing{\paragraph}{0pt}{1ex plus .1ex minus .2ex}{.5em}

\usepackage[T1]{fontenc}
\usepackage[utf8]{inputenc}

\usepackage{mlmodern}

\usepackage[labelfont=bf,font=small,labelsep=period]{caption}
\usepackage{microtype}

\let\originalleft\left
\let\originalright\right
\renewcommand{\left}{\mathopen{}\mathclose\bgroup\originalleft}
\renewcommand{\right}{\aftergroup\egroup\originalright}

\usepackage{amsmath}
\usepackage{amssymb}
\usepackage{amsfonts}
\usepackage{latexsym}
\usepackage{amsthm}
\usepackage{amsxtra}
\usepackage{amscd}
\usepackage{bbm}
\usepackage{mathrsfs}
\usepackage{bm}
\usepackage{mathtools}

\usepackage{graphicx, color}
\usepackage{tikz}
\usetikzlibrary{arrows.meta}

\definecolor{darkred}{rgb}{0.9,0,0.3}
\definecolor{darkblue}{rgb}{0,0.3,0.9}

\definecolor{vdarkred}{rgb}{0.6,0,0.2}
\definecolor{vdarkblue}{rgb}{0,0.2,0.6}
\usepackage[pdftex, colorlinks, linkcolor=vdarkblue,citecolor=vdarkred,pagebackref]{hyperref}
\RequirePackage[capitalize,nameinlink,noabbrev]{cleveref}

\usepackage{booktabs}
\usepackage[nottoc,notlof,notlot]{tocbibind}
\usepackage{cite} 

\numberwithin{equation}{section}
\numberwithin{figure}{section}

\usepackage{enumitem}
\makeatletter
\let\it@m\item
\RenewDocumentCommand{\item}{ o }{%
  \IfValueTF{#1}
    {\it@m[#1]\phantomsection\protected@edef\@currentlabel{#1}}
    {\it@m}
}
\makeatother

\theoremstyle{plain} 
\newtheorem{theorem}{Theorem}[section]
\newtheorem*{theorem*}{Theorem}
\newtheorem{lemma}[theorem]{Lemma}
\newtheorem*{lemma*}{Lemma}
\newtheorem{corollary}[theorem]{Corollary}
\newtheorem*{corollary*}{Corollary}
\newtheorem{proposition}[theorem]{Proposition}
\newtheorem*{proposition*}{Proposition}

\newtheorem*{conjecture*}{Conjecture}

\theoremstyle{definition} 
\newtheorem{definition}[theorem]{Definition}
\newtheorem*{definition*}{Definition}

\newtheorem*{example*}{Example}
\newtheorem{remark}[theorem]{Remark}
\newtheorem*{remark*}{Remark}
\newtheorem{assumption}[theorem]{Assumption}
\newtheorem*{assumption*}{Assumption}

\renewcommand{\r}{\mathrm} 
\newcommand{\bb}{\mathbb} 
\renewcommand{\cal}{\mathcal} 
 
\newcommand{\fra}{\mathfrak} 
\newcommand{\ol}[1]{\overline{#1} \!\,} 

\renewcommand{\P}{\mathbb{P}}
\newcommand{\E}{\mathbb{E}}
\newcommand{\R}{\mathbb{R}}
\newcommand{\C}{\mathbb{C}}
\newcommand{\N}{\mathbb{N}}

\newcommand{\ee}{\r e}
\newcommand{\ii}{\r i}

\newcommand{\col}{\vcentcolon}
\newcommand*{\deq}{\mathrel{\vcenter{\baselineskip0.65ex \lineskiplimit0pt \hbox{.}\hbox{.}}}=}

\newcommand{\eqdist}{\overset{\r d}{=}}

\renewcommand{\leq}{\leqslant}
\renewcommand{\geq}{\geqslant}
\renewcommand{\epsilon}{\varepsilon}

\newcommand{\floor}[1] {\lfloor #1 \rfloor}

\newcommand{\cond}{\,\vert\,}

\newcommand{\p}[1]{(#1)}
\newcommand{\pb}[1]{\bigl(#1\bigr)}
\newcommand{\pB}[1]{\Bigl(#1\Bigr)}
\newcommand{\pbb}[1]{\biggl(#1\biggr)}
\newcommand{\pBB}[1]{\Biggl(#1\Biggr)}

\newcommand{\q}[1]{[#1]}
\newcommand{\qb}[1]{\bigl[#1\bigr]}
\newcommand{\qB}[1]{\Bigl[#1\Bigr]}

\newcommand{\h}[1]{\{#1\}}
\newcommand{\hb}[1]{\bigl\{#1\bigr\}}
\newcommand{\hB}[1]{\Bigl\{#1\Bigr\}}
\newcommand{\hbb}[1]{\biggl\{#1\biggr\}}
\newcommand{\hBB}[1]{\Biggl\{#1\Biggr\}}

\newcommand{\abs}[1]{\lvert #1 \rvert}
\newcommand{\absb}[1]{\bigl\lvert #1 \bigr\rvert}

\newcommand{\absbb}[1]{\biggl\lvert #1 \biggr\rvert}

\newcommand{\norm}[1]{\lVert #1 \rVert}
\newcommand{\normb}[1]{\bigl\lVert #1 \bigr\rVert}

\newcommand{\normbb}[1]{\biggl\lVert #1 \biggr\rVert}
\newcommand{\normBB}[1]{\Biggl\lVert #1 \Biggr\rVert}

\newcommand{\ang}[1]{\langle #1 \rangle}
\newcommand{\angb}[1]{\bigl\langle #1 \bigr\rangle}

\newcommand{\scalar}[2]{\langle#1 \mspace{2mu}, #2\rangle}

\DeclareMathOperator{\tr}{Tr}

\DeclareMathOperator{\re}{Re}
\DeclareMathOperator{\im}{Im}

\newcommand{\Ac}{\mathring{A}} 
\newcommand{\HS}{{\r{HS}}} 

\allowdisplaybreaks

\title{Optimal eigenstate thermalization by relabelling}
\author{Joscha Henheik \and Antti Knowles}

\begin{document}
\maketitle

\begin{abstract}

We prove the eigenstate thermalization hypothesis (ETH) for $N \times N$ Hermitian random matrices whose law is invariant under permutations of the coordinates. The only input of our argument is the isotropic delocalization of the eigenvectors. In particular, optimal delocalization yields optimal ETH (both up to constants). The latter features a previously unknown transition in the tail behaviour of the eigenvector overlaps, which takes place when the stable rank of the traceless part of the observable is of order $\log N$. As applications, we obtain ETH for Erd\H{o}s--Rényi graphs and random $d$-regular graphs. Our proof extends a relabelling argument of Bauerschmidt, Knowles, and Yau. Its key new ingredient is a Hanson--Wright-type inequality for bilinear forms of randomly permuted vectors.
\end{abstract}

\setcounter{tocdepth}{1}

\section{Introduction and main result} \label{sec:intro}

The \emph{eigenstate thermalization hypothesis} (ETH) states that the eigenvectors $\bm u_i$ of a sufficiently chaotic quantum Hamiltonian $H$ become uniformly distributed in phase space as the dimension $N$ of the underlying Hilbert space grows, in the sense that the quantum expectation $\scalar{\bm u_i}{A \bm u_i}$ of a physical observable $A$ is well approximated by its microcanonical average. It is considered a hallmark of quantum chaos, with applications in, for instance, cold-atom physics \cite{RigolDunjkoOlshanii,KaufmanEtAl}, quantum many-body dynamics \cite{DAlessioEtAl,FoiniKurchan,PappalardiFoiniKurchan}, and holography \cite{LoweThorlacius}.

The quantitative study of the eigenvector overlaps $\scalar{\bm u_i}{A \bm u_j}$ goes back to Feingold and Peres \cite{FeingoldPeres}, who argued that the diagonal fluctuations around the microcanonical average and the off-diagonal overlaps at nearby energies have the same semiclassical scale. Using a random matrix model, Deutsch \cite{deutsch} proposed ETH as a mechanism for the emergence of statistical mechanics in isolated quantum systems\footnote{On the mathematical side, the quantum ergodicity theorems of Shnirel'man, Colin de Verdière, and Zelditch \cite{Shnirelman,ColinDeVerdiere,Zelditch} established equidistribution for a density-one subsequence of Laplace eigenfunctions whenever the geodesic flow is ergodic. On negatively curved manifolds, Rudnick and Sarnak \cite{RudnickSarnak} conjectured equidistribution for the full sequence, which is known as quantum unique ergodicity.}. Shortly afterwards, Srednicki \cite{srednicki,Srednicki99} proposed to model the fluctuations of the overlaps by centred random variables $R_{ij}$ of order one. More precisely, for $H \bm u_i = E_i \bm u_i$, Srednicki's ansatz reads
\begin{equation} \label{eq:Srednicki}
\scalar{\bm u_i}{A \bm u_j} = \delta_{ij} \, a_A(\bar E) + \ee^{-S(\bar E)/2} f_A(\bar E, \omega) \, R_{ij}\,, \qquad \bar E \deq \frac{E_i + E_j}{2}\,, \quad \omega \deq E_i - E_j\,.
\end{equation}
Here, $a_A$ is the microcanonical average, $S$ is the thermodynamic entropy, and the smooth function $f_A$ describes how the size of the fluctuations depends on the energy and on the frequency.

In this paper, we show that, for Hermitian random matrices whose law is invariant under permutations of the coordinates, ETH is a consequence of the isotropic delocalization of the eigenvectors. In this setting, the microcanonical average is the normalized trace $\ang{A} \deq \frac{1}{N} \tr A$. We denote by $\Ac \deq A - \ang{A}$ the traceless part of $A$, and by $\norm{\Ac}$ and $\norm{\Ac}_\HS$ its operator norm and its Hilbert--Schmidt norm, respectively. For $\Ac \neq 0$, the analogue of $R_{ij}$ from \eqref{eq:Srednicki} is the normalized overlap
\begin{equation} \label{eq:Rij}
R_{ij}^{(A)} \deq \frac{N}{\norm{\Ac}_\HS} \pb{\scalar{\bm u_i}{A \bm u_j} - \delta_{ij} \ang{A}}\,.
\end{equation}
Our main result, Theorem \ref{thm:ETH} below, is an estimate on the upper tail of $\abs{R_{ij}^{(A)}}$. It shows that the size of the rare fluctuations of $R_{ij}^{(A)}$ depends on the \emph{stable rank}
\begin{equation} \label{eq:stablerank}
r(\Ac) \deq \frac{\norm{\Ac}_\HS^2}{\norm{\Ac}^2}
\end{equation}
of $\Ac$, with a transition when $r(\Ac)$ is of order $\log N$. If the eigenvectors are optimally delocalized, then our estimate is optimal, up to constants. As applications, we obtain ETH for Erd\H{o}s--Rényi graphs and random $d$-regular graphs.

Our proof extends the relabelling argument of Bauerschmidt, Knowles, and Yau \cite{BKY}, which was originally used to prove local probabilistic quantum unique ergodicity for random regular graphs. Its key new ingredient is a Hanson--Wright-type inequality for bilinear forms of randomly permuted vectors. We refer to Section \ref{subsec:overview} below for an overview of the proof.

\paragraph{Notation}
We abbreviate $[N] \deq \{1, \dots, N\}$ and $\sum_a \equiv \sum_{a \in [N]}$. 
Every quantity that is not explicitly fixed or constant is a sequence depending on $N$. We write $x \ll y$, or $y \gg x$, if $x/y \to 0$ as $N \to \infty$. We write $x \asymp y$ to mean that there is a constant $C$ such that $x \leq C y$ and $y \leq C x$. Vectors are written in bold and their entries in ordinary type, e.g.\ $\bm x = (x_a)_{a \in [N]}$ and $\bm u_i = (u_i(a))_{a \in [N]}$. We denote by $\bm e_a$ the standard basis vector in $\C^N$ with entries $(\bm e_a)_b = \delta_{ab}$, the unit vector in the constant direction by $\bm e = N^{-1/2} (1, \dots, 1)^*$, and the indicator function of a set $S$ by $\bm 1_S \deq \sum_{a \in S} \bm e_a$. For two vectors $\bm x = (x_a)_{a \in [N]}$ and $\bm y = (y_a)_{a \in [N]}$ in $\C^N$, we use the standard scalar product $\scalar{\bm x}{\bm y} \deq \sum_a \ol x_a y_a$. We use $\norm{\bm x}_2$ and $\norm{\bm x}_\infty$ to denote the Euclidean and maximum norms of a vector $\bm x$, respectively.
 For a matrix $A \in \C^{N \times N}$, we use the operator norm $\norm{A}$, the Hilbert--Schmidt norm $\norm{A}_\HS \deq (\tr A^* A)^{1/2}$, the normalized trace $\ang{A} \deq \frac{1}{N} \tr A$, and the traceless part $\Ac \deq A - \ang{A}$. We use the symbol $\eqdist$ for equality in distribution of random variables.

\subsection{Results}
Let $H = H^* \in \C^{N \times N}$ be a Hermitian random matrix with eigenvalues $\lambda_1 \geq \cdots \geq \lambda_N$ and associated orthonormal eigenvectors $\bm u_1, \dots, \bm u_N$. We consider a subset of the eigenvectors, indexed by a set $\cal I \subset [N]$. The set $\cal I$ may be random, provided that it is a function of the eigenvalues of $H$ only. Typical examples are the set $\cal I = [N]$ of all eigenvectors and the set $\cal I = \h{i \in [N] \col \abs{\lambda_i} \leq 2 - \kappa}$ of bulk eigenvectors, for some constant $\kappa > 0$.

\begin{assumption}[Permutation invariance] \label{ass:invariant}
For any deterministic permutation matrix $P \in \R^{N \times N}$ we have
\begin{equation*}
\pb{H\,, (\bm u_i \bm u_i^*)_{i \in \cal I}} \eqdist \pb{P H P^*\,, (P \bm u_i \bm u_i^* P^*)_{i \in \cal I}}\,.
\end{equation*}
\end{assumption}

If the eigenvalues of $H$ are almost surely simple, then Assumption \ref{ass:invariant} is equivalent to the invariance of the law of $H$ under permutations of the coordinates, $H \eqdist P H P^*$. In the presence of degenerate eigenvalues, it is also a condition on the choice of the eigenvectors. For instance, it is satisfied if $H \eqdist P H P^*$ and if, conditionally on $H$, the eigenvectors associated with each eigenvalue are chosen uniformly at random among all orthonormal bases of the corresponding eigenspace.

We can now state our main result.

\begin{theorem}[ETH by permutation invariance] \label{thm:ETH}
Suppose that Assumption \ref{ass:invariant} holds, and let $\nu \equiv \nu_N \geq 1$ be deterministic.
Then for any $D, K > 0$ there exists a constant $C \equiv C(D,K) > 0$ such that, if
\begin{equation} \label{eq:iso}
\P \pBB{\max_{i \in \cal I} \abs{\scalar{\bm w}{\bm u_i}} > K \nu \, \sqrt{\frac{\log N}{N}}} \leq N^{-D - 2}
\end{equation}
for all deterministic unit vectors $\bm w \in \C^N$, then
\begin{equation} \label{eq:eth}
\P \pBB{\max_{i,j \in \cal I} \absb{\scalar{\bm u_i}{A \bm u_j} - \delta_{ij} \ang{A}} > \frac{C \nu^2}{N} \pb{\sqrt{\log N} \, \norm{\Ac}_\HS + (\log N) \norm{\Ac}}} \leq N^{-D}
\end{equation}
for all deterministic $A \in \C^{N \times N}$.
\end{theorem}

The proof of Theorem \ref{thm:ETH} is given in Section \ref{sec:proof}. An immediate application of Theorem \ref{thm:ETH} is \emph{optimal ETH} (see Remark \ref{rem:optimal} below) for permutation invariant\footnote{That is, the diagonal entries have the same law and the off-diagonal entries have the same law; see Section \ref{sec:discussion} for more details.} Wigner matrices, uniformly in the spectrum; see Section \ref{sec:discussion} below for more details. Moreover, in Section \ref{sec:graphs} we apply Theorem \ref{thm:ETH} to random graphs. For the Erd\H{o}s--Rényi graph $\bb G(N,p)$ in the regime $C (\log N)^2 \leq Np \leq N^{1 - \kappa}$, we obtain optimal ETH in the bulk of the spectrum. If $Np$ grows polynomially in $N$, we obtain ETH for all nontrivial eigenvectors, up to factors of $N^\epsilon$; see Corollary \ref{cor:er}. For random $d$-regular graphs, we obtain ETH for all nontrivial eigenvectors provided that $\min \h{d, N-1-d} \gg (\log N)^4 / (\log \log N)^2$; see Corollary \ref{cor:regular}. If $d \geq 3$ is fixed, we obtain ETH in the bulk of the spectrum, outside of an event of polynomially small probability; see Proposition \ref{prop:fixed}.

\begin{figure}[!ht]
\begin{center}
\begin{tikzpicture}[x=2.3cm, y=0.95cm, line cap=round, line join=round]
\draw[->] (-2.6,-2.6) -- (2.75,-2.6) node[right] {$r$};
\draw[->] (-2.6,-2.6) -- (-2.6,2.9) node[left] {$\Lambda(r)$};
\draw[densely dotted] (0,-2.6) -- (0,0) -- (-2.6,0);
\draw (0,-2.53) -- (0,-2.67) node[below] {$\log N$};
\draw (-2.57,0) -- (-2.63,0) node[left] {$\frac{\log N}{N}$};
\draw[dashed, thick, vdarkred] (-2.4,0) -- (2.4,0) node[pos=0.8, below] {\small operator norm};
\draw[dashed, thick, vdarkblue] (-2.4,-2.4) -- (2.4,2.4) node[pos=0.2, sloped, above] {\small Hilbert--Schmidt norm};
\draw[very thick] plot[domain=-2.4:2.4, samples=75, variable=\t] ({\t}, {ln(1 + exp(\t))});
\filldraw[fill=white] (0,0) circle[radius=2pt];
\end{tikzpicture}
\end{center}
\caption{The bound in \eqref{eq:eth} with $\nu = 1$ can be written as $C \norm{\Ac} \, \Lambda(r(\Ac))$, with $\Lambda(r) \deq \frac{1}{N} (\log N + \sqrt{r \log N})$. We plot $\Lambda$ as a function of the stable rank $r$ (solid line), with logarithmic scales on both axes. The two dashed lines are the contributions $\frac{1}{N} \log N$ of the operator norm and $\frac{1}{N} \sqrt{r \log N}$ of the Hilbert--Schmidt norm, which coincide at $r = \log N$.
\label{fig:ethrate}}
\end{figure}
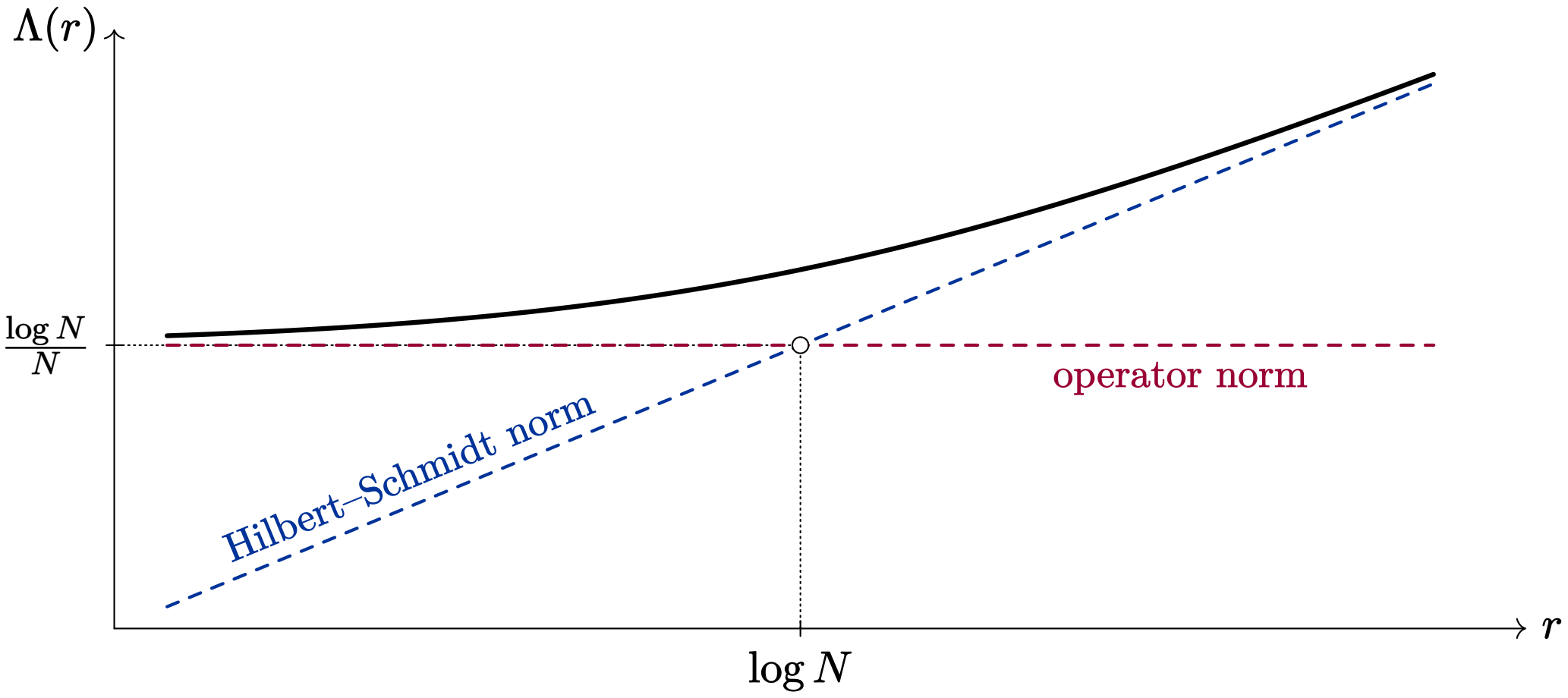

\begin{remark}[Optimal ETH] \label{rem:optimal}
We refer to \eqref{eq:iso} with $\nu = 1$ as \emph{optimal isotropic delocalization}. It bounds the largest overlap with any given unit vector by $\sqrt{(\log N) / N}$, which is the correct scale for instance for the Gaussian Orthogonal Ensemble (GOE)\footnote{The GOE is by definition an $N \times N$ real symmetric matrix whose upper-triangular entries are independent mean-zero Gaussian random variables, with variances $2/N$ on the diagonal and $1/N$ elsewhere. For the GOE and any deterministic unit vector $\bm w \in \R^N$, the ratio $\max_{i \in [N]} \abs{\scalar{\bm w}{\bm u_i}} / \sqrt{2 (\log N) / N}$ converges to $1$ in probability; see Appendix \ref{app:goe}.}. In this case, Theorem \ref{thm:ETH} yields
\begin{equation} \label{eq:ethR}
\P \pBB{\max_{i,j \in \cal I} \abs{R_{ij}^{(A)}} > C \pbb{\sqrt{\log N} + (\log N) \Big/ \sqrt{r(\Ac)}}} \leq N^{-D}\,.
\end{equation}
We call this estimate \emph{optimal ETH}, since both terms are necessary already for a single eigenvector of the GOE; see Remark \ref{rem:GOE} below. They are of the same size when $r(\Ac) \asymp \log N$; see Figure \ref{fig:ethrate}. Conversely, choosing $A = \bm w \bm w^*$ and $i = j$ in \eqref{eq:eth} recovers \eqref{eq:iso}, up to the values of $D$ and $K$.
\end{remark}

\begin{remark}[Optimality for GOE] \label{rem:GOE}
Let $\bm u_i$ be an eigenvector of the GOE, and let $A \in \R^{N \times N}$ be deterministic and symmetric with $\Ac \neq 0$. If $A$ is an orthogonal projection of fixed rank $m$, then $N \scalar{\bm u_i}{A \bm u_i} - m$ converges in distribution to $\chi_m^2 - m$, which has an exponential upper tail. If, on the other hand, $r(\Ac) \to \infty$, then $R_{ii}^{(A)}$ converges in distribution to a centred Gaussian random variable with variance $2$. The transition between these two regimes is captured by the $L^s$-norm of $R_{ii}^{(A)}$, which satisfies
\begin{equation} \label{eq:GOEmoments}
\pB{\E \absb{R_{ii}^{(A)}}^s}^{1/s} \asymp \sqrt{s} + \frac{s}{\sqrt{r(\Ac)}} \qquad \text{for} \quad 2 \leq s \leq N\,.
\end{equation}
As a consequence, for any fixed $D > 0$, the $(1 - N^{-D})$-quantile of $\abs{R_{ii}^{(A)}}$ is comparable to the right-hand side evaluated at $s = \log N$, up to constants depending only on $D$. Thus, if $1 \ll r(\Ac) \ll \log N$, then the typical fluctuations are already Gaussian, while the size of these rare fluctuations is still determined by the operator norm. The proofs of these statements are given in Appendix \ref{sec:GOE_optimality}.
\end{remark}

Next, we apply Theorem \ref{thm:ETH} to coordinate projections. For $S \subset [N]$ we define the mass of $\bm u_i$ on $S$ through
\begin{equation*}
M_i(S) \deq \sum_{a \in S} \abs{u_i(a)}^2\,.
\end{equation*}

\begin{corollary}[No gaps on prescribed sets] \label{cor:sets}
Fix $C_0, D, K > 0$, and suppose that the assumptions of Theorem \ref{thm:ETH}, including \eqref{eq:iso}, hold with $D$ replaced by $D + C_0$. Let $\fra S$ be a (possibly random) family of at most $N^{C_0}$ subsets of $[N]$, which is independent of $H$ and the choice of its eigenvectors. Then there exists a constant $C \equiv C(C_0,D,K) > 0$ such that, with probability at least $1 - N^{-D}$, for all $i \in \cal I$ and $S \in \fra S$ we have
\begin{equation} \label{eq:sets}
\absbb{M_i(S) - \frac{\abs{S}}{N}} \leq \frac{C \nu^2}{N} \pBB{\sqrt{\abs{S} \pbb{1 - \frac{\abs{S}}{N}} \log N} + \log N}\,.
\end{equation}
In particular, if $\nu = 1$ then, after a possible increase of the constant $C$, with probability at least $1 - N^{-D}$ we have
\begin{equation} \label{eq:sets_relative}
\absbb{M_i(S) - \frac{\abs{S}}{N}} \leq \epsilon \, \frac{\abs{S}}{N}
\end{equation}
for all $0 < \epsilon \leq 1$, $i \in \cal I$, and $S \in \fra S$ satisfying $\abs{S} \geq C \epsilon^{-2} \log N$.
\end{corollary}
\begin{proof}
By conditioning on $\fra S$, we may assume that $\fra S$ is deterministic. For $S \in \fra S$, the orthogonal projection $\Pi_S \deq \sum_{a \in S} \bm e_a \bm e_a^*$ satisfies
\begin{equation*}
\scalar{\bm u_i}{\Pi_S \bm u_i} = M_i(S)\,, \qquad \ang{\Pi_S} = \frac{\abs{S}}{N}\,, \qquad \normb{\mathring{\Pi}_S}_\HS^2 = \abs{S} \pbb{1 - \frac{\abs{S}}{N}}\,, \qquad \normb{\mathring{\Pi}_S} \leq 1\,.
\end{equation*}
Hence, \eqref{eq:sets} follows from Theorem \ref{thm:ETH} with $A = \Pi_S$ and $D$ replaced by $D + C_0$, and a union bound over $S \in \fra S$. If $\nu = 1$, dividing \eqref{eq:sets} by $\abs{S}/N$ bounds the relative error by $C \pb{\sqrt{(\log N) / \abs{S}} + (\log N) / \abs{S}}$, and \eqref{eq:sets_relative} follows.
\end{proof}

For $\epsilon \leq 1/2$ and $\abs{S} \leq N/2$, the condition $\abs{S} \geq C \epsilon^{-2} \log N$ in Corollary \ref{cor:sets} is optimal up to the value of $C$, even if one is only interested in a lower bound on $M_i(S)$ for a single deterministic set $S$ and a single eigenvector $\bm u_i$; see Appendix \ref{sec:optimal_nogaps}.

The no-gaps delocalization of Rudelson and Vershynin \cite[Theorems 1.3 and 1.5]{RV} provides a lower bound on $M_i(S)$ simultaneously for all eigenvectors and all sets $S$ of admissible size, including sets that depend on the eigenvectors. In contrast, Corollary \ref{cor:sets} provides two-sided control of $M_i(S)$ around $\abs{S}/N$, for a polynomially large family $\fra S$ of sets that are independent of the eigenvectors. This independence (and hence also an upper bound on the size of $\fra S$) is essential. Indeed, let $\bm u$ be uniformly distributed on the unit sphere of $\R^N$, let $1 \ll m \ll N$, and let $S$ be the set of the $m$ smallest coordinates of $\bm u$ in absolute value. Then $S$ is uniformly distributed among the subsets of $[N]$ of size $m$, and it is easy to see that $\frac{N}{m} \sum_{a \in S} \abs{u(a)}^2$ converges to zero in probability. If $S$ is replaced with an independent uniformly distributed set of the same size, the limit is one.

\subsection{Related results and discussion} \label{sec:discussion}

The idea of exploiting the invariance under relabelling goes back to \cite[Section 8]{BKY}, where it was used to prove local probabilistic quantum unique ergodicity for random regular graphs. In \cite[Corollary 8.5]{BKY} the authors estimate $\sum_a f_a \abs{u_i(a)}^2$ for deterministic weights $f_a$ satisfying $\sum_a f_a = 0$, which amounts to ETH for $i = j$ and diagonal observables. Theorem \ref{thm:ETH} applies to arbitrary observables and all pairs of eigenvectors. Moreover, even for diagonal observables, our estimate \eqref{eq:capdiag} below improves the dependence on $\norm{\bm u_i}_\infty$ and on $\log N$ obtained in \cite{BKY}.

For \emph{Wigner matrices}\footnote{A Wigner matrix is a Hermitian random matrix whose upper-triangular entries are independent mean-zero random variables with constant off-diagonal variance and bounded moments of sufficiently high order.}, the best currently known ETH bound for all eigenvectors that does not rely on permutation invariance is
\begin{equation} \label{eq:Wigner}
\P \pBB{\max_{i,j \in [N]} \absb{\scalar{\bm u_i}{A \bm u_j} - \delta_{ij} \ang{A}} > \frac{C N^\epsilon}{N} \norm{\Ac}_\HS} \leq N^{-D}
\end{equation}
for any deterministic $A$ and any fixed $\epsilon, D > 0$ with $C \equiv C(\epsilon, D)$. For observables of bounded operator norm $\norm{\Ac}$, ETH was proved in \cite[Theorem 2.2]{CES}. Subsequently, the operator norm $\norm{\Ac}$ was upgraded to the  Hilbert--Schmidt norm $\norm{\Ac}_\HS$ from \eqref{eq:Wigner} in the bulk of the spectrum \cite[Theorem 2.6]{CESRank}. The estimate \eqref{eq:Wigner} throughout the spectrum, including the edges, was proved in \cite[Theorem 2.2]{CEH}.

Theorem \ref{thm:ETH} replaces the factor $N^\epsilon$ in \eqref{eq:Wigner} with the optimal logarithmic factor, provided that the Wigner matrix satisfies Assumption \ref{ass:invariant}. For a real symmetric Wigner matrix, this holds if all diagonal entries have the same law and all off-diagonal entries have the same law. For a complex Hermitian Wigner matrix, it suffices to assume in addition that the law of the off-diagonal entries is invariant under complex conjugation. For such matrices, the optimal isotropic delocalization of all eigenvectors was proved in \cite[Theorem 1.2]{BL}\footnote{In \cite{BL}, the matrix entries are assumed to have subexponential tails. This assumption was removed in \cite[Remark 2.4]{CL}.}. Hence, Theorem \ref{thm:ETH} yields optimal ETH \eqref{eq:ethR} with $\cal I = [N]$.

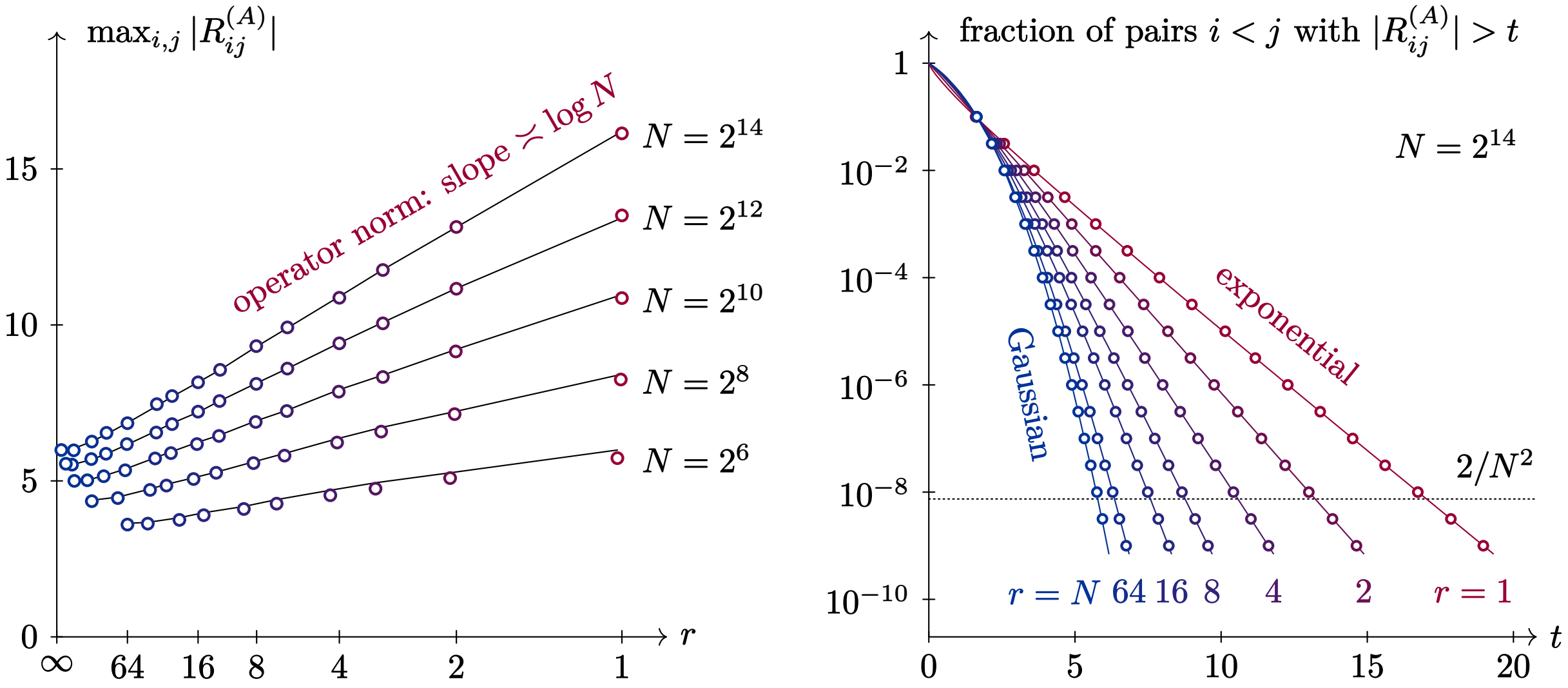
\begin{figure}[!ht]
\begin{center}
\begin{tikzpicture}[line cap=round, line join=round]
\begin{scope}[x=5.8cm, y=0.32cm]
\draw[->] (0,0) -- (1.08,0) node[right] {\small $r$};
\draw[->] (0,0) -- (0,19.4);
\node[right] at (0.03,19.4) {\small $\max_{i,j} \, \abs{R_{ij}^{(A)}}$};
\foreach \x/\r in {0/\infty, 0.125/64, 0.25/16, 0.3536/8, 0.5/4, 0.7071/2, 1/1} \draw (\x,0.2) -- (\x,-0.2) node[below] {\small $\r$};
\foreach \y in {0, 5, 10, 15} \draw (0.01,\y) -- (-0.01,\y) node[left] {\small $\y$};
\draw plot coordinates {(0.992,5.99) (0.696,5.26) (0.564,4.94) (0.484,4.70) (0.389,4.40) (0.331,4.18) (0.260,3.98) (0.217,3.82) (0.161,3.67) (0.125,3.64)};
\foreach \x/\y in {0.992/5.73, 0.696/5.09, 0.564/4.75, 0.484/4.54, 0.389/4.27, 0.331/4.10, 0.260/3.90, 0.217/3.75, 0.161/3.63, 0.125/3.60} {\pgfmathsetmacro{\c}{100*\x} \filldraw[thick, draw=vdarkred!\c!vdarkblue, fill=white] (\x,\y) circle[radius=1.6pt];}
\node[right=2pt] at (1,5.73) {\small $N = 2^{6}$};
\draw plot coordinates {(0.998,8.41) (0.704,7.22) (0.574,6.71) (0.496,6.35) (0.403,5.88) (0.348,5.61) (0.282,5.28) (0.242,5.10) (0.194,4.89) (0.165,4.74) (0.108,4.48) (0.062,4.38)};
\foreach \x/\y in {0.998/8.25, 0.704/7.14, 0.574/6.58, 0.496/6.23, 0.403/5.81, 0.348/5.57, 0.282/5.26, 0.242/5.06, 0.194/4.85, 0.165/4.71, 0.108/4.45, 0.062/4.35} {\pgfmathsetmacro{\c}{100*\x} \filldraw[thick, draw=vdarkred!\c!vdarkblue, fill=white] (\x,\y) circle[radius=1.6pt];}
\node[right=2pt] at (1,8.25) {\small $N = 2^{8}$};
\draw plot coordinates {(1.000,10.97) (0.706,9.21) (0.577,8.39) (0.499,7.92) (0.407,7.26) (0.352,6.92) (0.287,6.46) (0.248,6.23) (0.202,5.93) (0.174,5.74) (0.121,5.38) (0.083,5.16) (0.054,5.03) (0.031,4.98)};
\foreach \x/\y in {1.000/10.86, 0.706/9.15, 0.577/8.33, 0.499/7.86, 0.407/7.24, 0.352/6.89, 0.287/6.44, 0.248/6.18, 0.202/5.89, 0.174/5.72, 0.121/5.34, 0.083/5.15, 0.054/5.02, 0.031/5.00} {\pgfmathsetmacro{\c}{100*\x} \filldraw[thick, draw=vdarkred!\c!vdarkblue, fill=white] (\x,\y) circle[radius=1.6pt];}
\node[right=2pt] at (1,10.86) {\small $N = 2^{10}$};
\draw plot coordinates {(1.000,13.43) (0.707,11.17) (0.577,10.08) (0.500,9.42) (0.408,8.60) (0.353,8.13) (0.288,7.56) (0.250,7.20) (0.204,6.85) (0.176,6.60) (0.124,6.16) (0.087,5.86) (0.061,5.68) (0.027,5.52) (0.016,5.50)};
\foreach \x/\y in {1.000/13.51, 0.707/11.16, 0.577/10.05, 0.500/9.41, 0.408/8.60, 0.353/8.11, 0.288/7.56, 0.250/7.22, 0.204/6.82, 0.176/6.55, 0.124/6.18, 0.087/5.87, 0.061/5.70, 0.027/5.52, 0.016/5.55} {\pgfmathsetmacro{\c}{100*\x} \filldraw[thick, draw=vdarkred!\c!vdarkblue, fill=white] (\x,\y) circle[radius=1.6pt];}
\node[right=2pt] at (1,13.51) {\small $N = 2^{12}$};
\draw plot coordinates {(1.000,16.20) (0.707,13.13) (0.577,11.77) (0.500,10.91) (0.408,9.90) (0.353,9.30) (0.289,8.56) (0.250,8.16) (0.204,7.70) (0.177,7.40) (0.125,6.86) (0.088,6.50) (0.062,6.26) (0.030,6.04) (0.008,5.97)};
\foreach \x/\y in {1.000/16.14, 0.707/13.14, 0.577/11.76, 0.500/10.87, 0.408/9.92, 0.353/9.32, 0.289/8.56, 0.250/8.16, 0.204/7.72, 0.177/7.46, 0.125/6.85, 0.088/6.54, 0.062/6.26, 0.030/5.98, 0.008/5.99} {\pgfmathsetmacro{\c}{100*\x} \filldraw[thick, draw=vdarkred!\c!vdarkblue, fill=white] (\x,\y) circle[radius=1.6pt];}
\node[right=2pt] at (1,16.14) {\small $N = 2^{14}$};
\node[vdarkred, rotate=30, above] at (0.68,13.35) {\small operator norm: slope $\asymp \log N$};
\end{scope}
\begin{scope}[shift={(8.95cm,5.885cm)}, x=0.3cm, y=0.55cm]
\draw[->] (0,-10.7) -- (20.8,-10.7) node[right] {\small $t$};
\draw[->] (0,-10.7) -- (0,0.6);
\node[right] at (0.6,0.6) {\small fraction of pairs $i < j$ with $\abs{R_{ij}^{(A)}} > t$};
\node[left] at (20.6,-1.5) {\small $N = 2^{14}$};
\foreach \x in {0, 5, 10, 15, 20} \draw (\x,-10.6) -- (\x,-10.8) node[below] {\small $\x$};
\draw (0.2,0) -- (-0.2,0) node[left] {\small $1$};
\foreach \y in {-2, -4, -6, -8, -10} \draw (0.2,\y) -- (-0.2,\y) node[left] {\small $10^{\y}$};
\draw[densely dotted] (0,-8.128) -- (20.8,-8.128) node[above left] {\small $2 / N^2$\!\!};
\draw[vdarkred!100!vdarkblue] plot[smooth] coordinates {(0.00,0.00) (0.09,-0.10) (0.29,-0.25) (0.69,-0.50) (1.13,-0.75) (1.60,-1.00) (2.58,-1.50) (3.60,-2.00) (5.72,-3.00) (7.88,-4.00) (10.07,-5.00) (12.28,-6.00) (14.50,-7.00) (16.74,-8.00) (19.31,-9.15)} node[below left, inner xsep=-6pt, yshift=-4pt] {\small $r = 1$};
\foreach \x/\y in {1.60/-1, 2.58/-1.5, 3.60/-2, 4.65/-2.5, 5.71/-3, 6.79/-3.5, 7.89/-4, 9.00/-4.5, 10.14/-5, 11.17/-5.5, 12.28/-6, 13.39/-6.5, 14.50/-7, 15.61/-7.5, 16.73/-8, 17.86/-8.5, 18.97/-9} \filldraw[thick, draw=vdarkred!100!vdarkblue, fill=white] (\x,\y) circle[radius=1.3pt];
\draw[vdarkred!71!vdarkblue] plot[smooth] coordinates {(0.00,0.00) (0.16,-0.10) (0.41,-0.25) (0.81,-0.50) (1.22,-0.75) (1.63,-1.00) (2.44,-1.50) (3.26,-2.00) (4.88,-3.00) (6.51,-4.00) (8.14,-5.00) (9.76,-6.00) (11.39,-7.00) (13.01,-8.00) (14.88,-9.15)} node[below, yshift=-4pt] {\small $2$};
\foreach \x/\y in {1.63/-1, 2.44/-1.5, 3.26/-2, 4.07/-2.5, 4.89/-3, 5.71/-3.5, 6.53/-4, 7.35/-4.5, 8.18/-5, 8.95/-5.5, 9.76/-6, 10.57/-6.5, 11.38/-7, 12.19/-7.5, 13.00/-8, 13.81/-8.5, 14.63/-9} \filldraw[thick, draw=vdarkred!71!vdarkblue, fill=white] (\x,\y) circle[radius=1.3pt];
\draw[vdarkred!50!vdarkblue] plot[smooth] coordinates {(0.00,0.00) (0.21,-0.10) (0.49,-0.25) (0.90,-0.50) (1.27,-0.75) (1.64,-1.00) (2.33,-1.50) (2.99,-2.00) (4.29,-3.00) (5.54,-4.00) (6.78,-5.00) (8.00,-6.00) (9.21,-7.00) (10.42,-8.00) (11.79,-9.15)} node[below, yshift=-4pt] {\small $4$};
\foreach \x/\y in {1.64/-1, 2.33/-1.5, 3.00/-2, 3.65/-2.5, 4.29/-3, 4.92/-3.5, 5.55/-4, 6.18/-4.5, 6.81/-5, 7.39/-5.5, 8.00/-6, 8.60/-6.5, 9.21/-7, 9.81/-7.5, 10.42/-8, 11.02/-8.5, 11.62/-9} \filldraw[thick, draw=vdarkred!50!vdarkblue, fill=white] (\x,\y) circle[radius=1.3pt];
\draw[vdarkred!35!vdarkblue] plot[smooth] coordinates {(0.00,0.00) (0.24,-0.10) (0.53,-0.25) (0.94,-0.50) (1.31,-0.75) (1.64,-1.00) (2.25,-1.50) (2.82,-2.00) (3.88,-3.00) (4.89,-4.00) (5.86,-5.00) (6.81,-6.00) (7.74,-7.00) (8.65,-8.00) (9.69,-9.15)} node[below, yshift=-4pt] {\small $8$};
\foreach \x/\y in {1.64/-1, 2.25/-1.5, 2.82/-2, 3.36/-2.5, 3.88/-3, 4.39/-3.5, 4.88/-4, 5.37/-4.5, 5.85/-5, 6.33/-5.5, 6.80/-6, 7.27/-6.5, 7.73/-7, 8.20/-7.5, 8.66/-8, 9.11/-8.5, 9.55/-9} \filldraw[thick, draw=vdarkred!35!vdarkblue, fill=white] (\x,\y) circle[radius=1.3pt];
\draw[vdarkred!25!vdarkblue] plot[smooth] coordinates {(0.00,0.00) (0.25,-0.10) (0.56,-0.25) (0.97,-0.50) (1.32,-0.75) (1.64,-1.00) (2.20,-1.50) (2.71,-2.00) (3.62,-3.00) (4.47,-4.00) (5.26,-5.00) (6.02,-6.00) (6.76,-7.00) (7.49,-8.00) (8.30,-9.15)} node[below, yshift=-4pt] {\small $16$};
\foreach \x/\y in {1.64/-1, 2.20/-1.5, 2.71/-2, 3.18/-2.5, 3.63/-3, 4.05/-3.5, 4.47/-4, 4.87/-4.5, 5.26/-5, 5.64/-5.5, 6.02/-6, 6.39/-6.5, 6.76/-7, 7.13/-7.5, 7.49/-8, 7.85/-8.5, 8.21/-9} \filldraw[thick, draw=vdarkred!25!vdarkblue, fill=white] (\x,\y) circle[radius=1.3pt];
\draw[vdarkred!12!vdarkblue] plot[smooth] coordinates {(0.00,0.00) (0.26,-0.10) (0.57,-0.25) (0.99,-0.50) (1.34,-0.75) (1.64,-1.00) (2.16,-1.50) (2.61,-2.00) (3.38,-3.00) (4.06,-4.00) (4.67,-5.00) (5.24,-6.00) (5.78,-7.00) (6.29,-8.00) (6.85,-9.15)} node[below, yshift=-4pt] {\small $64$};
\foreach \x/\y in {1.64/-1, 2.16/-1.5, 2.61/-2, 3.01/-2.5, 3.38/-3, 3.73/-3.5, 4.06/-4, 4.37/-4.5, 4.67/-5, 4.96/-5.5, 5.24/-6, 5.51/-6.5, 5.77/-7, 6.03/-7.5, 6.29/-8, 6.52/-8.5, 6.75/-9} \filldraw[thick, draw=vdarkred!12!vdarkblue, fill=white] (\x,\y) circle[radius=1.3pt];
\draw[vdarkred!1!vdarkblue] plot[smooth] coordinates {(0.00,0.00) (0.26,-0.10) (0.58,-0.25) (1.00,-0.50) (1.35,-0.75) (1.64,-1.00) (2.15,-1.50) (2.58,-2.00) (3.29,-3.00) (3.89,-4.00) (4.42,-5.00) (4.89,-6.00) (5.32,-7.00) (5.73,-8.00) (6.16,-9.15)} node[below left, inner xsep=2pt, yshift=-4pt] {\small $r = N$};
\foreach \x/\y in {1.64/-1, 2.15/-1.5, 2.58/-2, 2.95/-2.5, 3.29/-3, 3.60/-3.5, 3.89/-4, 4.16/-4.5, 4.42/-5, 4.66/-5.5, 4.89/-6, 5.11/-6.5, 5.32/-7, 5.54/-7.5, 5.75/-8, 5.94/-8.5} \filldraw[thick, draw=vdarkred!1!vdarkblue, fill=white] (\x,\y) circle[radius=1.3pt];
\node[vdarkred, rotate=-39, above] at (11.6,-5.3) {\small exponential};
\node[vdarkblue, rotate=-79, below] at (4.35,-6.07) {\small Gaussian};
\end{scope}
\end{tikzpicture}
\end{center}
\caption{The simulated normalized overlaps $R_{ij}^{(A)}$ for random sign matrices (circles), compared with the GOE (solid lines). Left: the median of $\max_{i,j} \abs{R_{ij}^{(A)}}$ as a function of the stable rank $r = r(\Ac)$, where the horizontal axis is linear in $1/\sqrt{r}$. In this coordinate, the bound $C \pb{\sqrt{\log N} + (\log N) / \sqrt{r}}$ from \eqref{eq:ethR} is a straight line. Its intercept $C \sqrt{\log N}$ is the contribution of the Hilbert--Schmidt norm, and its slope $C \log N$ is the contribution of the operator norm. The leftmost circle for each $N$ corresponds to $r = N$, where the term $C \sqrt{\log N}$ dominates. Right: the fraction of pairs $i < j$ satisfying $\abs{R_{ij}^{(A)}} > t$, for $N = 2^{14}$ and several values of $r$. The tail is Gaussian for $t \ll \sqrt{r}$ and exponential for $t \gg \sqrt{r}$; see \eqref{Rij_tail}.
The dotted line is at height $2/N^2$, which corresponds to a single pair $i < j$. Hence, a curve crosses it at the typical size of the maximum of $\abs{R_{ij}^{(A)}}$ over all pairs; these crossings coincide with the top curve of the left panel. The crossings take place in the Gaussian regime, at $t \asymp \sqrt{\log N}$, if $r \gg \log N$, and in the exponential regime, at $t \asymp (\log N) / \sqrt{r}$, if $r \ll \log N$.
\label{fig:simulation}}
\end{figure}

Both terms in \eqref{eq:ethR} are visible in simulations, as illustrated in Figure \ref{fig:simulation}. There, the entries of $H$ on and above the diagonal are independent and uniform random signs. As in the proof of Corollary \ref{cor:sets}, we take $A = \Pi_S$ to be the projection onto a set $S$ of $m \leq N/2$ uniformly distributed coordinates, so that $r(\Ac) = m / (1 - m/N)$ ranges from $N/(N-1)$ for $m = 1$ to $N$ for $m = N/2$. The right panel of Figure \ref{fig:simulation} shows the origin of the two terms in \eqref{eq:ethR}. For the GOE and symmetric $A$, the moment estimate \eqref{eq:GOEmoments} also holds for $R_{ij}^{(A)}$ with $i \neq j$\footnote{Let $i \neq j$, and choose the signs of the eigenvectors uniformly at random. Since the pairs $(\bm u_i, \bm u_j)$ and $\frac{1}{\sqrt{2}} (\bm u_i + \bm u_j, \bm u_i - \bm u_j)$ have the same law, we have $R_{ij}^{(A)} \eqdist \frac{1}{2} \p{R_{ii}^{(A)} - R_{jj}^{(A)}}$. Moreover, $\sum_l R_{ll}^{(A)} = 0$ implies $\E \q{R_{jj}^{(A)} \cond \bm u_i} = - \frac{1}{N-1} R_{ii}^{(A)}$. By the triangle inequality and Jensen's inequality, the $L^s$-norm of $R_{ij}^{(A)}$ therefore lies between $\frac{1}{2}$ and $1$ times that of $R_{ii}^{(A)}$, for any $s \geq 1$.}. This yields the tail estimate
\begin{equation} \label{Rij_tail}
- \log \P \pB{\absb{R_{ij}^{(A)}} > t} \asymp \min \hb{t^2, \sqrt{r} \, t} \qquad \text{for all} \quad i,j \in [N] \quad \text{and} \quad C \leq t \leq c \sqrt{N}\,,
\end{equation}
where $r = r(\Ac)$. Hence, the tail is Gaussian for $t \ll \sqrt{r}$ and exponential for $t \gg \sqrt{r}$. The maximum of $\absb{R_{ij}^{(A)}}$ over all $i,j \in [N]$ is typically of the size $t$ at which this probability is of order $N^{-2}$, i.e.\ $\min \h{t^2, \sqrt{r} \, t} \asymp \log N$. If $r \gg \log N$, this level is reached while the tail is still Gaussian, so that $t \asymp \sqrt{\log N}$. If $r \ll \log N$, it is reached only after the tail has become exponential, so that $t \asymp (\log N) / \sqrt{r}$. These are the two terms in \eqref{eq:ethR}. The simulations show the same behaviour for random sign matrices.

For Wigner matrices without permutation invariance, one could attempt to prove \eqref{eq:eth} with $\nu = 1$ by sharpening the two-resolvent estimates from \cite[Section 2.2]{CEH}. Indeed, abbreviating $G(z) \deq (H - z)^{-1}$, $z_1 \deq \lambda_i + \ii \eta_1$, and $z_2 \deq \lambda_j + \ii \eta_2$ with $\eta_1, \eta_2 > 0$, we deduce from the spectral decomposition of $H$ that
\begin{equation*}
\absb{\scalar{\bm u_i}{\Ac \bm u_j}}^2 \leq N \eta_1 \eta_2 \, \angb{\im G(z_1) \, \Ac \, \im G(z_2) \, \Ac^*}\,.
\end{equation*}
This approach would require a local law for the right-hand side down to the optimal energy-dependent scales $\eta_1$ and $\eta_2$, uniformly from the bulk to both edges. Moreover, this local law would have to retain the two separate contributions $\sqrt{\log N} \, \norm{\Ac}_\HS$ and $(\log N) \norm{\Ac}$, in the spirit of the Schatten norm estimates from \cite[Theorem 3.3]{CEHOTOC}. A further difficulty lies in the zigzag strategy used in \cite{CEH, CEHOTOC}, where the quadratic variation of the martingale associated with a chain of $k$ resolvents involves chains of $2k$ resolvents. This hierarchy is closed at a fixed $k$ using the reduction inequality \cite[Lemma 4.6]{CEH}, which squanders factors of order $\frac{1}{N \eta} \ll 1$, and has therefore so far only been used up to factors of $N^\epsilon$ (as in the notion of stochastic domination $\prec$ from Definition \ref{def:stoch_dom} below). In order to recover the optimal logarithmic factors, one may therefore have to control chains whose length grows with $N$, with sharp bounds on the combinatorial accumulation of the errors.

Beyond Wigner matrices, ETH has been established for several classes of random matrices whose laws are in general not invariant under permutations of the coordinates. For \emph{generalized Wigner matrices}, whose entries have variances of order $1/N$ that sum to one in each row, the estimate \eqref{eq:Wigner} was proved in \cite[Theorem 1.4]{BLQUE} if $A$ is an orthogonal projection; see also \cite[Theorem 1.3]{BCLX} for the Gaussian fluctuations of $\scalar{\bm u_i}{A \bm u_i}$ at the spectral edge of Wigner matrices, for observables of large rank. For observables of bounded operator norm, ETH was proved in \cite[Theorem 2.3]{ADXY} for a class of generalized Wigner matrices, and in \cite[Theorem 2.7]{CEHK} for the bulk eigenvectors of \emph{deformed Wigner matrices} $H = D + W$, where $D$ is deterministic and $W$ is a Wigner matrix; see also \cite[Theorem 2.2]{CEHS} for the singular vectors of $D + X$, where $X$ has i.i.d.\ entries. In the deformed case, the microcanonical average is no longer $\ang{A}$, but the energy-dependent quantity $\ang{A \im M(\lambda_i)} / \ang{\im M(\lambda_i)}$, where $M(z)$ is the deterministic approximation of $G(z)$ determined by the matrix Dyson equation. With this modification, the analogue of \eqref{eq:Wigner} was proved in the bulk for \emph{Wigner-type matrices}, which have independent entries with general variances, in \cite[Theorem 2.3]{ERWignerType}, and throughout the spectrum for general mean-field random matrices with correlated entries in \cite[Theorem 2.6]{EHR}; in the latter case, the fluctuations are larger near cusps of the density of states. Outside of the mean-field setting, ETH for diagonal observables was proved in \cite[Corollary 3.5]{ERBand} for the bulk eigenvectors of a large class of \emph{random band matrices} in the delocalized phase. Weaker forms of ETH, for projections onto blocks of coordinates, were proved for Gaussian random band matrices in the bulk \cite{YYBand} and at the edge \cite{YYEdge}, in higher dimensions \cite{DYYY2D, DYYY3D}, and for related random block models \cite{YYBlock, TYY, FSYY}. Finally, ETH for local observables was proved in \cite[Theorem 3.1]{SHRE} for translation-invariant mean-field spin systems.

\subsection{Overview of the proof} \label{subsec:overview}
We now sketch the proof of Theorem \ref{thm:ETH}. Let $P$ be a uniformly distributed random permutation matrix that is independent of $H$ and its eigenvectors. Assumption \ref{ass:invariant} implies that
\begin{equation*}
\pB{\absb{\scalar{\bm u_i}{\Ac \bm u_j}}}_{i,j \in \cal I} \eqdist \pB{\absb{\scalar{P \bm u_i}{\Ac P \bm u_j}}}_{i,j \in \cal I}\,.
\end{equation*}
On the right-hand side, we condition on the eigenvectors and use only the randomness of $P$. Note that, while in \cite[Theorem 8.2]{BKY} the permutation invariance was used to turn entrywise estimates on the resolvent into an isotropic local law, here we apply it directly to the eigenvectors. The proof consists of two steps.
\begin{enumerate}
\item
\emph{Coordinate tails of the eigenvectors.} By \eqref{eq:iso} with $\bm w = \bm e_a$, each coordinate $u_i(a)$ is bounded by $K \nu \sqrt{(\log N) / N}$. This does not rule out that as many as $\frac{N}{K^2 \nu^2 \log N}$ coordinates are of this size, and it is therefore not sufficient to obtain the optimal estimate \eqref{eq:eth}. In Lemma \ref{lem:tails} below, we apply the assumption \eqref{eq:iso} to the normalized indicator function of a random set of coordinates, and deduce that the empirical distribution of the rescaled coordinates $\sqrt{N} u_i(a) / \nu$ has subgaussian tails.
\item
\emph{Concentration for random permutations.} In Lemma \ref{lem:perm} below, we prove a variant of the Hanson--Wright inequality \cite{HW71, Wright73, RVHW} for the bilinear form $\scalar{P \bm x}{A P \bm y}$, where $\bm x$ and $\bm y$ are deterministic vectors that are permuted by the same random permutation $P$. The key point is that this estimate depends on $\bm x$ and $\bm y$ only through the tails of the empirical distributions of their coordinates, which were controlled in the first step. It yields both terms in \eqref{eq:eth}.
\end{enumerate}

\subsection*{Acknowledgments and AI declaration}
JH gratefully acknowledges interesting discussions with Giorgio Cipolloni and László Erd\H{o}s about the problem of proving optimal ETH via local laws. AK acknowledges funding from the European Research Council (ERC) and the Swiss State Secretariat for Education, Research and Innovation (SERI) through the consolidator grant ProbQuant, as well as funding from the Swiss National Science Foundation through the NCCR SwissMAP grant.

This paper was written with heavy assistance from GPT-6.2 Astra and Claude Opus 5.5 and 5.6, which we used, in particular, for proof exploration, writing, proofreading, revising, drawing figures, and searching the literature.

\section{Proof of Theorem \ref{thm:ETH}} \label{sec:proof}

The proof of Theorem \ref{thm:ETH} relies on the following two lemmas, which are proved in Sections \ref{sec:tails} and \ref{sec:perm}, respectively. The first one establishes subgaussian tails for uniformly sampled coordinates of the eigenvectors.

\begin{lemma}[Empirical coordinate tails] \label{lem:tails}
Let $D, K > 0$, and suppose that \eqref{eq:iso} holds for all deterministic unit vectors $\bm w \in \C^N$. Then there exist constants $C, c > 0$, depending only on $D$ and $K$, such that, with probability at least $1 - \frac{1}{2} N^{-D}$, every eigenvector $\bm u_i$ with $i \in \cal I$ satisfies
\begin{equation*}
\frac{1}{N} \# \hb{a \col \sqrt{N} \, \abs{u_i(a)} > \nu t} \leq C \ee^{-c t^2} \qquad \text{for any} \quad t \geq 0\,.
\end{equation*}
In particular, on the same event,
\begin{equation} \label{eq:tails}
\max_{i \in \cal I} \frac{1}{N} \sum_a \exp \pbb{\frac{N \abs{u_i(a)}^2}{C^2 \nu^2}} \leq 2\,.
\end{equation}
\end{lemma}

The second lemma is a \emph{concentration estimate} for the uniform measure on the $N \times N$ permutation matrices. It can be regarded as an extension of the classical \emph{Hanson--Wright inequality} \cite{HW71, Wright73, RVHW}, which applies only to $\bm x = \bm y$ with independent entries. In contrast, here we consider random permutations, for which independence breaks down, and two \emph{different} vectors $\bm x, \bm y$.

\begin{lemma}[Concentration of measure for permutations] \label{lem:perm}
Let $\bm x, \bm y \in \C^N$ with $\bm x, \bm y \perp \bm e$ satisfy
\begin{equation} \label{eq:moment}
\frac{1}{N} \sum_a \ee^{\abs{x_a}^2 / \cal K_x^2} \leq 2\,, \qquad \frac{1}{N} \sum_a \ee^{\abs{y_a}^2 / \cal K_y^2} \leq 2 \qquad \text{for some} \quad \cal K_x, \cal K_y > 0\,.
\end{equation}
For $s \geq 1$ and a (scalar) random variable $X$, we write $\norm{X}_s \deq \pb{\E_P \qb{\abs{X}^s}}^{1/s}$, where $\E_P$ is the expectation with respect to the uniform measure on all $N \times N$ permutation matrices. There exists a universal constant $C > 0$ such that, for any deterministic matrix $A \in \C^{N \times N}$, the random variable $F \deq \scalar{P \bm x}{A P \bm y}$ satisfies
\begin{equation} \label{eq:perm}
\norm{F - \E_P F}_s \leq C \cal K_x \cal K_y \pb{\sqrt{s} \, \norm{A}_\HS + s \norm{A}} \qquad \text{for any} \quad s \geq 1\,.
\end{equation}
Moreover, for a deterministic $\bm h$, we have the linear estimate
\begin{equation} \label{eq:linest}
\norm{\scalar{\bm h}{P \bm x}}_s \leq C \cal K_x \sqrt{s} \, \norm{\bm h}_2\,.
\end{equation}
\end{lemma}

\begin{remark}
The factor $\cal K_x$ has the interpretation of the $\psi_2$-Orlicz norm of $\bm x$,
\begin{equation*}
\norm{\bm x}_{\psi_2} \deq \inf \hBB{\cal K > 0 \col \frac{1}{N} \sum_{a} \exp \pbb{\frac{\abs{x_a}^2}{\cal K^2}} \leq 2}\,.
\end{equation*}
Hence, Lemma \ref{lem:perm} states that if $P$ is a uniformly distributed random permutation matrix in $\R^{N \times N}$, there exists a universal constant $C > 0$ such that, for any deterministic $\bm x, \bm y \in \C^N$ satisfying $\bm x, \bm y \perp \bm e$, any deterministic $\bm h \in \C^N$ and $A \in \C^{N \times N}$, and any $s \geq 1$, we have
\begin{align*}
\norm{\scalar{\bm h}{P \bm x}}_s &\leq C \sqrt{s} \, \norm{\bm h}_2 \norm{\bm x}_{\psi_2}\,,
\\
\normb{\scalar{P \bm x}{A P \bm y} - \E \scalar{P \bm x}{A P \bm y}}_{s} &\leq C \pB{\sqrt{s} \, \norm{A}_\HS + s \, \norm{A}} \, \norm{\bm x}_{\psi_2} \, \norm{\bm y}_{\psi_2}\,.
\end{align*}
\end{remark}

For $\bm x = \bm y \in \R^N$ and real symmetric $A$ with zero diagonal, the same two matrix norms were obtained in \cite[Theorem 1]{SSMultislice}, but with $\cal K_x^2$ replaced by the factor $(\max_a x_a - \min_a x_a)^2$. For two real vectors, the estimate from \cite[Theorem 1.1]{ZXDH} yields the factor $\norm{\bm x}_\infty \norm{\bm y}_\infty$. The corresponding factor $\cal K_x \cal K_y$ in \eqref{eq:perm} can be much smaller if only a few coordinates are large. This is why we require Lemma \ref{lem:perm} in order to obtain the optimal ETH.

We now deduce Theorem \ref{thm:ETH} from Lemmas \ref{lem:tails} and \ref{lem:perm}.

\begin{proof}[Proof of Theorem \ref{thm:ETH}]
Denote $\alpha_i \deq \scalar{\bm e}{\bm u_i}$. Every permutation $P$ satisfies $P \bm e = \bm e$. Moreover, the matrix $\E_P P^* \Ac P$ has constant diagonal and constant off-diagonal entries, and the former vanish since $\Ac$ is traceless. Therefore, its eigenvalue along $\bm e$ is $\scalar{\bm e}{\Ac \bm e}$ and its eigenvalue on $\bm e^\perp$ is $-\scalar{\bm e}{\Ac \bm e} / (N-1)$. We conclude that
\begin{equation} \label{eq:flat}
\E_P \scalar{P \bm u_i}{\Ac P \bm u_j} = \frac{N}{N-1} \scalar{\bm e}{\Ac \bm e} \pb{\bar \alpha_i \alpha_j - \delta_{ij} / N}\,.
\end{equation}
By \eqref{eq:iso} with $\bm w = \bm e$ we have $\max_{i \in \cal I} \abs{\alpha_i} \leq K \nu \sqrt{(\log N)/N}$, and hence
\begin{equation} \label{eq:expbound}
\absb{\E_P \scalar{P \bm u_i}{\Ac P \bm u_j}} \leq \frac{C \nu^2}{N} (\log N) \norm{\Ac}\,,
\end{equation}
both with probability at least $1 - N^{-D-2}$. Here, and in the rest of the proof, $C$ denotes a generic constant depending only on $D$ and $K$.

We now fix eigenvectors $\bm u_i, \bm u_j$ satisfying $\abs{\alpha_i} + \abs{\alpha_j} \leq 2 K \nu \sqrt{(\log N)/N}$ and \eqref{eq:tails}. In order to apply Lemma \ref{lem:perm}, we subtract the flat component by writing
\begin{equation} \label{eq:decompose}
\bm x_i \deq \sqrt{N} \, (I - \bm e \bm e^*) \bm u_i\,, \qquad \text{and thus} \qquad P \bm u_i = \alpha_i \bm e + \frac{1}{\sqrt{N}} P \bm x_i\,.
\end{equation}
By \eqref{eq:tails} and Jensen's inequality for the empirical means, the (empirically) centred vectors $\bm x_i, \bm x_j \perp \bm e$ satisfy the assumption \eqref{eq:moment}. Hence, Lemma \ref{lem:perm} applies with $\cal K_{x_i} = C \nu$, and together with \eqref{eq:flat} it yields
\begin{equation}
\begin{split}
\normb{\scalar{P \bm u_i}{\Ac P \bm u_j}}_s &\leq \frac{C \nu^2}{N} (\log N) \norm{\Ac} + \normb{\scalar{P \bm u_i}{\Ac P \bm u_j} - \E_P[\scalar{P \bm u_i}{\Ac P \bm u_j}]}_s
\\
&\leq \frac{C \nu^2}{N} (\log N) \norm{\Ac} + \frac{1}{N} \normb{\scalar{P \bm x_i}{\Ac P \bm x_j} - \E_P[\scalar{P \bm x_i}{\Ac P \bm x_j}]}_s
\\
&\qquad + \frac{\abs{\alpha_i}}{\sqrt{N}} \, \normb{\scalar{\bm e}{\Ac P \bm x_j}}_s + \frac{\abs{\alpha_j}}{\sqrt{N}} \, \normb{\scalar{P \bm x_i}{\Ac \bm e}}_s
\\
&\leq \frac{C \nu^2}{N} \qB{\pb{\log N + s} \norm{\Ac} + \sqrt{s} \, \norm{\Ac}_\HS}
\end{split}
\end{equation}
with probability at least $1 - N^{-D-2} - \frac{1}{2} N^{-D}$. Here, in the first step we subtracted and added the expectation and used \eqref{eq:expbound}. In the second step we used \eqref{eq:decompose} and $\E_P \scalar{P \bm x_i}{\Ac \bm e} = \E_P \scalar{\bm e}{\Ac P \bm x_j} = 0$. In the last step we applied Lemma \ref{lem:perm} and absorbed all constants into the generic constant $C$.

The claim now follows from Markov's inequality with $s = (D+5) \log N$ and a union bound over the at most $N^2$ pairs of eigenvectors, since the total error probability is bounded by $N^{-D-2} + \frac{1}{2} N^{-D} + N^2 N^{-D-5} \leq N^{-D}$.
\end{proof}

The rest of this section is devoted to the proofs of Lemmas \ref{lem:tails} and \ref{lem:perm}.

\subsection{Counting large coordinates: Proof of Lemma \ref{lem:tails}} \label{sec:tails}

We first explain the main idea of the proof. A bound on the individual coordinates allows for $N / \log N$ entries of size $\sqrt{(\log N) / N}$. In order to count the large entries, we therefore test several coordinates at once, by testing the eigenvectors against the normalized indicator function of a random set of coordinates. If an eigenvector has many large entries, then there is a chance that the random set selects only large entries in one quadrant of the complex plane, whose projections along its bisector add up. By an appropriate choice of the parameters, the probability of this event is at least $N^{-1/4}$. On the other hand, once the set is fixed, isotropic delocalization yields a much smaller upper bound on the probability of such a large overlap. Comparing these two probabilities yields a Gaussian upper bound on the fraction of large coordinates, and integrating this bound yields \eqref{eq:tails}. A similar count of random subsets and change of conditioning was used in \cite[Lemmas 6.1--6.2]{RVRect} in an estimate of the smallest singular value.

\begin{proof}[Proof of Lemma \ref{lem:tails}]
The proof is divided into three steps.

\paragraph*{Step 1: testing for large coordinates} Write $\bm x_i \deq \sqrt{N} \, \bm u_i / \nu$. By \eqref{eq:iso}, every deterministic unit vector $\bm w$ satisfies
\begin{equation*}
\P \pbb{\max_{i \in \cal I} \abs{\scalar{\bm w}{\bm x_i}} > K \sqrt{\log N}} \leq N^{-D-2}\,.
\end{equation*}
Choosing $\bm w$ to be each of the $N$ coordinate vectors and using a union bound, we find that $\max_{i \in \cal I, \, a \in [N]} \abs{x_{ia}} \leq K \sqrt{\log N}$, except with probability at most $N^{-D-1}$.

Fix $1 \leq t \leq K \sqrt{\log N}$. Let $S \subset [N]$ be a uniformly distributed random subset with $k$ elements, independent of the eigenvectors, where
\begin{equation*}
k \deq \left\lceil \frac{4 K^2 \log N}{t^2} \right\rceil\,, \qquad \bm w_S \deq \frac{\bm 1_S}{\sqrt{k}}\,.
\end{equation*}
Suppose that, for some $i \in \cal I$, the entries $x_{ia}$, $a \in S$, all have modulus greater than $t$ and lie in one quadrant. If $\theta$ is the angle of its bisector, then each entry makes an angle of at most $\pi/4$ with that direction. Hence,
\begin{equation*}
\abs{\scalar{\bm w_S}{\bm x_i}} = \frac{1}{\sqrt{k}} \absbb{\sum_{a \in S} x_{ia}} \geq \frac{1}{\sqrt{k}} \sum_{a \in S} \re (\ee^{-\ii \theta} x_{ia}) \geq t \sqrt{k/2} > K \sqrt{\log N}\,.
\end{equation*}

\paragraph*{Step 2: the overlap in two orders of conditioning} Let $T_t$ be the event that $\max_{i \in \cal I} \abs{\scalar{\bm w_S}{\bm x_i}} > K \sqrt{\log N}$. We first condition on $S$. Then the test vector $\bm w_S$ is fixed and the eigenvectors retain their original law, so that Step 1 yields $\P(T_t \cond S) \leq N^{-D-2}$ and hence also $\P(T_t) \leq N^{-D-2}$.

Next, we condition on the eigenvectors. Set $q \deq \exp(-t^2 / (20 K^2))$, and let $E_t$ be the event that some $\bm u_i$ with $i \in \cal I$ has more than $8Nq$ rescaled coordinates of modulus greater than $t$. For such an eigenvector, one of the four quadrants contains $m \geq 2Nq$ of these entries. Since $q \geq N^{-1/20}$ and $k \leq 4 K^2 \log N + 1$, we have $k \leq N q$ for all sufficiently large $N$. Since $S$ is uniformly distributed among the $\binom{N}{k}$ subsets of size $k$, and exactly $\binom{m}{k}$ of these are contained in the set of the $m$ large coordinates in the chosen quadrant, the probability that all sampled coordinates lie there is
\begin{equation*}
\frac{\binom{m}{k}}{\binom{N}{k}} = \prod_{j=0}^{k-1} \frac{m-j}{N-j} \geq \pbb{\frac{m-k+1}{N}}^k \geq q^k\,.
\end{equation*}
Moreover, $k t^2 \leq 4 K^2 \log N + t^2 \leq 5 K^2 \log N$, so that $q^k \geq N^{-1/4}$ throughout the range of $t$. By Step 1, every such sample gives $T_t$. Averaging over the eigenvectors and using the upper bound obtained by conditioning on $S$, we conclude that
\begin{equation} \label{eq:detect}
N^{-1/4} \P(E_t) \leq \P(T_t) \leq N^{-D-2}\,.
\end{equation}

\paragraph*{Step 3: passing to all thresholds and integrating the tail} We apply \eqref{eq:detect} to the integer levels from $1$ to $\floor{K \sqrt{\log N}}$. Each event $E_t$ has probability at most $N^{-D-7/4}$. Using a union bound over these levels and the exceptional event for the maximum of the coordinates from Step 1, we find that the error probability is bounded by
\begin{equation*}
N^{-D-1} + \floor{K \sqrt{\log N}} N^{-D-7/4} \leq \frac{1}{2} N^{-D}
\end{equation*}
for sufficiently large $N$.

On the complement of these events, we estimate the number of rescaled entries of an eigenvector with modulus greater than $t$. For $t > K \sqrt{\log N}$ it is zero, by Step 1. For $2 \leq t \leq K \sqrt{\log N}$ it is bounded by the corresponding number at $\floor{t} \geq t/2$. For $0 \leq t < 2$ we use the trivial bound $N$. Hence, there exist constants $C, c > 0$, depending only on $D$ and $K$, such that, simultaneously for every $i \in \cal I$ and $t \geq 0$,
\begin{equation} \label{eq:Gausstail}
\frac{1}{N} \# \h{a \in [N] \col \abs{x_{ia}} > t} \leq C \ee^{-c t^2}\,.
\end{equation}
Up to an adjustment of the constants, \eqref{eq:tails} follows from \eqref{eq:Gausstail} by a standard argument, whose details we omit.
\end{proof}

\subsection{Overlaps and permutations: Proof of Lemma \ref{lem:perm}} \label{sec:perm}

Throughout this subsection, we write $(P \bm x)_a = x_{\pi(a)}$, where $\pi \col [N] \to [N]$ is the permutation associated with $P$. The proof consists of three steps, whose ideas we now explain.

In Step 1, we use that permutations are \emph{negatively associated} \cite{JDP} to estimate a correlated exponential moment by an uncorrelated one. This yields the linear estimate \eqref{eq:linear}, and it also allows us to handle the diagonal of $A$, where the permutation moves each product $\ol x_j y_j$ as a single entry. Although the coordinates of $\bm x$ and $\bm y$ satisfy the subgaussian bounds \eqref{eq:moment}, their products in general satisfy only a subexponential bound at scale $\cal K_x \cal K_y$, i.e.\ their $L^s$-norms can be of order $s$. This is why Step 1 contains two versions of the linear estimate, a subgaussian and a subexponential one.

Off the diagonal, we split the positions into two sets. Conditioning on which labels are assigned to each set makes their orders independent; this is done in Step 2, using the same conditioning on the image of a block as in \cite[Section 3.2, Eq.\ (3.6)]{ZXDH}. We can then use the subgaussian linear estimate once on each set; this is done in Step 3. The Gaussian test and the computation with singular values in Step 3 also appear in Steps 3 and 4 of the proof of the Hanson--Wright inequality in \cite[Theorem 1.1]{RVHW}.

\begin{proof}[Proof of Lemma \ref{lem:perm}]
We proceed in three steps.

\paragraph*{Step 1: a linear estimate and its application to the diagonal} Let $\bm z \perp \bm e$ be a deterministic vector. Let $U$ be uniformly distributed on $[N]$ and set $Z \deq z_U$. Thus, $\E f(Z) = N^{-1} \sum_j f(z_j)$, and $\bm z \perp \bm e$ implies $\E Z = 0$. Each $X_a \deq z_{\pi(a)}$ has the law of $Z$, and together the $X_a$ use every coordinate index exactly once.

Suppose first that $\bm z$ is real and that the entries of the deterministic test vector are nonnegative, $h_a \geq 0$. In the terminology of \cite{JDP}, sampling without replacement (i.e.\ a permutation) is \emph{negatively associated}: by \cite[Section 3.2(a)]{JDP}, coordinatewise nondecreasing functions of two disjoint groups of positions have nonpositive covariance. We apply this to $f_a(t) \deq \ee^{\lambda h_a t}$ with $\lambda \geq 0$. These functions are positive and nondecreasing, so that $\prod_{a=2}^N f_a(X_a)$ is nondecreasing in each argument. Separating the first position from the rest and then repeating the argument, we obtain
\begin{equation}
\E_\pi \prod_{a=1}^N \ee^{\lambda h_a X_a} = \E_\pi \prod_{a=1}^N f_a(X_a) \leq \E_\pi f_1(X_1) \, \E_\pi \prod_{a=2}^N f_a(X_a) \leq \prod_{a=1}^N \E_\pi f_a(X_a) = \prod_{a=1}^N \E \ee^{\lambda h_a Z}\,.
\end{equation}
The left-hand side is $\E_\pi \ee^{\lambda \Phi}$, where $\Phi \deq \sum_a h_a X_a$. The right-hand side is the exponential moment of $\sum_a h_a Z_a$ for independent copies $Z_a$ of $Z$, which amounts to choosing a fresh uniform index for each position. Applying the same comparison to $-\bm z$ bounds the upper tail of $-\Phi$, and hence the lower tail of $\Phi$.

It remains to estimate the exponential moment of one coordinate $Z = z_U$. Under the subexponential assumption $\E \ee^{\abs{Z}/\cal K} \leq 2$, expanding the exponential yields $\E \abs{Z}^r \leq 2 r! \cal K^r$ for every integer $r \geq 2$. Under the subgaussian assumption $\E \ee^{\abs{Z}^2 / \cal K^2} \leq 2$, the same expansion yields $\E \abs{Z}^{2r} \leq 2 r! \cal K^{2r}$, so that the Cauchy--Schwarz inequality gives the same bound on $\E \abs{Z}^r$. Since $\bm z \perp \bm e$ implies $\E Z = 0$, the linear term in the exponential series vanishes. Hence, under either assumption,
\begin{equation*}
\E \ee^{vZ} \leq 1 + 2 \sum_{r=2}^\infty (\abs{v} \cal K)^r \leq \ee^{4 v^2 \cal K^2}\,, \qquad \abs{v} \cal K \leq \tfrac{1}{2}\,.
\end{equation*}
Under the subgaussian assumption, this estimate holds for every real $v$ by Young's inequality.

We now apply the above comparison for permutations, with $v = \lambda h_a$, to both $\Phi$ and $-\Phi$. This yields
\begin{equation*}
\E_\pi \ee^{\lambda \abs{\Phi}} \leq \E_\pi \ee^{\lambda \Phi} + \E_\pi \ee^{-\lambda \Phi} \leq 2 \ee^{4 \lambda^2 \cal K^2 \norm{\bm h}_2^2}\,.
\end{equation*}
In the subgaussian case, this holds for every $\lambda > 0$. In the subexponential case, we also need $\lambda \cal K \norm{\bm h}_\infty \leq \tfrac{1}{2}$, so that the estimate applies to every $v = \lambda h_a$.

In order to obtain the $L^s$-bound on $\Phi = \scalar{\bm h}{P \bm z}$, we choose $\lambda = \sqrt{s} / (2 \cal K \norm{\bm h}_2)$ for $\bm h \neq 0$. (In the subexponential case, we take the smaller of this value and $1 / (2 \cal K \norm{\bm h}_\infty)$.) Using $t^s \leq (s/\ee)^s \ee^t$ with $t = \lambda \abs{\Phi}$, we obtain
\begin{equation*}
\E_\pi \abs{\Phi}^s \leq \lambda^{-s} \pbb{\frac{s}{\ee}}^s \, \E_\pi \ee^{\lambda \abs{\Phi}} \leq 2 \pbb{\frac{s}{\lambda}}^s\,.
\end{equation*}
Plugging in these two choices of $\lambda$ yields, for $s \geq 1$,
\begin{align} \label{eq:linear}
\norm{\scalar{\bm h}{P \bm z}}_s &\leq C \cal K \sqrt{s} \, \norm{\bm h}_2 && \text{if} \quad \E \ee^{\abs{Z}^2 / \cal K^2} \leq 2\,,
\\ \label{eq:bern}
\norm{\scalar{\bm h}{P \bm z}}_s &\leq C \cal K \pb{\sqrt{s} \, \norm{\bm h}_2 + s \norm{\bm h}_\infty} && \text{if} \quad \E \ee^{\abs{Z} / \cal K} \leq 2\,.
\end{align}
Taking $\bm z = \bm x$ in \eqref{eq:linear}, we obtain the linear estimate \eqref{eq:linest} for $h_a \geq 0$ and real $\bm z$. For signed $h_a$, we split $\bm h$ into its positive and negative parts and use the triangle inequality in $L^s$. For complex vectors $\bm h, \bm z$, we expand the scalar product into four real weighted sums, noting that the real and imaginary parts of $\bm z$ are both orthogonal to $\bm e$. This concludes the proof of \eqref{eq:linest} in the general case. The same argument extends \eqref{eq:bern} to complex $\bm h$ and $\bm z$.

Next, we estimate the diagonal contribution to $F$. We define
\begin{equation*}
F_{\r{diag}} \deq \sum_{a=1}^N A_{aa} \, \ol{x_{\pi(a)}} y_{\pi(a)}\,, \qquad F_{\r{off}} \deq F - F_{\r{diag}}\,.
\end{equation*}
As in \cite[Proposition 8.3 (i)]{BKY}, the same permutation moves the two factors of each diagonal product together. Thus, setting
\begin{equation*}
\mu \deq \frac{1}{N} \sum_{j=1}^N \ol{x_j} y_j\,, \qquad z_j \deq \ol{x_j} y_j - \mu\,,
\end{equation*}
we have $\bm z \perp \bm e$ and
\begin{equation*}
F_{\r{diag}} - \E_\pi F_{\r{diag}} = \sum_a A_{aa} z_{\pi(a)}\,.
\end{equation*}
We verify the assumption of the subexponential estimate \eqref{eq:bern}. By the Cauchy--Schwarz inequality,
\begin{equation*}
\E \ee^{\abs{x_U y_U} / (\cal K_x \cal K_y)} \leq \pb{\E \ee^{\abs{x_U}^2 / \cal K_x^2}}^{1/2} \pb{\E \ee^{\abs{y_U}^2 / \cal K_y^2}}^{1/2} \leq 2\,.
\end{equation*}
Since $\mu = \E[\ol{x_U} y_U]$, Jensen's inequality yields $\ee^{\abs{\mu} / (\cal K_x \cal K_y)} \leq 2$. Hence,
\begin{equation*}
\E \ee^{\abs{z_U} / (2 \cal K_x \cal K_y)} \leq \ee^{\abs{\mu} / (2 \cal K_x \cal K_y)} \pb{\E \ee^{\abs{x_U y_U} / (\cal K_x \cal K_y)}}^{1/2} \leq 2\,.
\end{equation*}
We may therefore apply \eqref{eq:bern} with $\cal K = 2 \cal K_x \cal K_y$ and $h_a = \ol{A_{aa}}$. Using $\sum_a \abs{A_{aa}}^2 \leq \norm{A}_\HS^2$ and $\max_a \abs{A_{aa}} \leq \norm{A}$, we conclude that
\begin{equation*}
\norm{F_{\r{diag}} - \E_\pi F_{\r{diag}}}_s \leq C \cal K_x \cal K_y \pb{\sqrt{s} \, \norm{A}_\HS + s \norm{A}}\,.
\end{equation*}

\paragraph*{Step 2: reduction of the off-diagonal sum to one bilinear form} In this step we write $F_{\r{off}}$ as an average of sums $F_{I,J}$ over two disjoint blocks of positions, and reduce the estimate of each $F_{I,J}$ to that of the first term in \eqref{eq:cross}, which is a bilinear form in two conditionally independent vectors. The other three terms in \eqref{eq:cross} contain block averages and can already be estimated using \eqref{eq:linear}.

\paragraph*{The random split} Independently of $\pi$, let $I \subset [N]$ be a uniformly distributed subset of size $m \deq \floor{N/2}$. Set $J \deq I^c$ and $n \deq N - m$. We denote by $A_{IJ} \col \C^J \to \C^I$ the submatrix of $A$ with rows in $I$ and columns in $J$, which acts by
\begin{equation*}
(A_{IJ} \bm v)_a = \sum_{b \in J} A_{ab} v_b\,, \qquad a \in I\,.
\end{equation*}
Thus, $\norm{A_{IJ}} \leq \norm{A}$ and $\norm{A_{IJ}}_\HS \leq \norm{A}_\HS$. Keeping only the terms of $F_{\r{off}}$ whose row lies in $I$ and whose column lies in $J$, we define
\begin{equation*}
F_{I,J} \deq \sum_{a \in I, \, b \in J} \ol{x_{\pi(a)}} A_{ab} y_{\pi(b)}\,.
\end{equation*}
Each ordered pair $a \neq b$ is kept with the same probability $p = mn / [N(N-1)] \geq 1/4$. Hence, for every fixed permutation $\pi$, we recover $F_{\r{off}}$ by averaging over the split,
\begin{equation*}
F_{\r{off}} = p^{-1} \E_I F_{I,J}\,.
\end{equation*}
Consequently,
\begin{equation*}
\norm{F_{\r{off}} - \E_\pi F_{\r{off}}}_s \leq p^{-1} \E_I \norm{F_{I,J} - \E_\pi F_{I,J}}_s \leq 8 \max_{\abs{I} = m} \norm{F_{I,I^c}}_s\,.
\end{equation*}
It therefore suffices to estimate $\norm{F_{I,J}}_s$ for a fixed split.

\paragraph*{Conditioning on the labels} Fix $I,J$ and condition on the set $S \deq \pi(I)$ of labels assigned to $I$. Conditionally on $S$, the restrictions $\pi|_I \col I \to S$ and $\pi|_J \col J \to S^c$ are independent uniform bijections, since each pair of such bijections specifies exactly one permutation.

Although $\bm x, \bm y \perp \bm e$, their averages on the chosen blocks can be nonzero. We therefore define the averages
\begin{equation*}
\alpha \deq \frac{1}{m} \sum_{r \in S} x_r\,, \qquad \beta \deq \frac{1}{n} \sum_{r \in S^c} y_r\,,
\end{equation*}
and set $\xi_a \deq x_{\pi(a)} - \alpha$ for $a \in I$ and $\zeta_b \deq y_{\pi(b)} - \beta$ for $b \in J$. Then $\bm \xi \perp \bm e_I$ and $\bm \zeta \perp \bm e_J$, where $\bm e_I \deq m^{-1/2} \bm 1_I$ and $\bm e_J \deq n^{-1/2} \bm 1_J$ are the normalized constant vectors on the two blocks. Expanding $F_{I,J}$ yields
\begin{equation} \label{eq:cross}
F_{I,J} = \scalar{\bm \xi}{A_{IJ} \bm \zeta} + \bar \alpha \, \scalar{\bm 1_I}{A_{IJ} \bm \zeta} + \beta \, \scalar{\bm \xi}{A_{IJ} \bm 1_J} + \bar \alpha \beta \, \scalar{\bm 1_I}{A_{IJ} \bm 1_J}\,.
\end{equation}

We now verify that \eqref{eq:linear} applies to both block vectors, uniformly in $S$. Since $m,n \geq N/3$, the average of $\ee^{\abs{x_r}^2 / \cal K_x^2}$ over $S$ is at most $6$. By Jensen's inequality, $\ee^{\abs{\alpha}^2 / \cal K_x^2} \leq 6$. Using $\abs{x_r - \alpha}^2 \leq 2 \abs{x_r}^2 + 2 \abs{\alpha}^2$, we obtain
\begin{equation*}
\frac{1}{m} \sum_{a \in I} \ee^{\abs{\xi_a}^2 / (16 \cal K_x^2)} \leq \ee^{\abs{\alpha}^2 / (8 \cal K_x^2)} \pbb{\frac{1}{m} \sum_{r \in S} \ee^{\abs{x_r}^2 / \cal K_x^2}}^{1/8} \leq 6^{1/4} < 2\,.
\end{equation*}
The same argument applies to $\bm \zeta$ on $J$. Thus, conditionally on $S$, the subgaussian scales in \eqref{eq:linear} are at most $4 \cal K_x$ for $\bm \xi$ and $4 \cal K_y$ for $\bm \zeta$.

\paragraph*{The three terms containing block averages} We now estimate the last three terms on the right-hand side of \eqref{eq:cross}. We begin with the $L^{2s}$-norm over the full permutation. Since
\begin{equation*}
\alpha = \frac{1}{m} \sum_{a \in I} (P \bm x)_a\,, \qquad \beta = \frac{1}{n} \sum_{b \in J} (P \bm y)_b\,,
\end{equation*}
applying \eqref{eq:linear} to $\bm x \perp \bm e$ and $\bm y \perp \bm e$ yields
\begin{equation*}
\norm{\alpha}_{2s} \leq C \cal K_x \sqrt{s/m}\,, \qquad \norm{\beta}_{2s} \leq C \cal K_y \sqrt{s/n}\,.
\end{equation*}
Next, we fix $S$ and write $\norm{\cdot}_{2s | S}$ for the conditional $L^{2s}$-norm. Applying \eqref{eq:linear} on the individual blocks yields
\begin{align*}
\norm{\scalar{\bm 1_I}{A_{IJ} \bm \zeta}}_{2s | S} &\leq C \cal K_y \sqrt{s} \, \norm{A_{IJ}^* \bm 1_I}_2 \leq C \cal K_y \sqrt{sm} \, \norm{A_{IJ}}\,,
\\
\norm{\scalar{\bm \xi}{A_{IJ} \bm 1_J}}_{2s | S} &\leq C \cal K_x \sqrt{s} \, \norm{A_{IJ} \bm 1_J}_2 \leq C \cal K_x \sqrt{sn} \, \norm{A_{IJ}}\,.
\end{align*}
These bounds are uniform in $S$, so that they also hold for the unconditional $L^{2s}$-norms. By Hölder's inequality, each mixed term in \eqref{eq:cross} is therefore bounded by $C \cal K_x \cal K_y s \norm{A_{IJ}}$: the factor $\sqrt{m}$ cancels against the one in the denominator of the bound for $\alpha$, and similarly for $\sqrt{n}$ and $\beta$. The last term in \eqref{eq:cross} satisfies the same bound, since $\norm{\alpha \beta}_s \leq \norm{\alpha}_{2s} \norm{\beta}_{2s}$ and $\abs{\scalar{\bm 1_I}{A_{IJ} \bm 1_J}} \leq \sqrt{mn} \, \norm{A_{IJ}}$. We have therefore proved that
\begin{equation*}
\normb{F_{I,J} - \scalar{\bm \xi}{A_{IJ} \bm \zeta}}_s \leq C \cal K_x \cal K_y s \norm{A_{IJ}} \leq C \cal K_x \cal K_y s \norm{A}\,.
\end{equation*}
The first term on the right-hand side of \eqref{eq:cross} is estimated in Step 3.

\paragraph*{Step 3: estimate of the remaining bilinear form} Fix the split $I,J$ and the set of labels $S = \pi(I)$. Conditionally on $S$, the vectors $\bm \xi$ and $\bm \zeta$ are independent, and by Step 2 each of them satisfies the subgaussian linear estimate \eqref{eq:linear}. We first fix $\bm \zeta$. Then $A_{IJ} \bm \zeta$ is a deterministic test vector, and the conditional distribution of $\bm \xi$ is unchanged. Applying \eqref{eq:linear} to $\bm \xi$ and averaging the $s$-th power over $\bm \zeta$ yields
\begin{equation*}
\norm{\scalar{\bm \xi}{A_{IJ} \bm \zeta}}_{s | S} \leq C \cal K_x \sqrt{s} \, \pb{\E_\pi[\norm{A_{IJ} \bm \zeta}_2^s \cond S]}^{1/s}\,.
\end{equation*}
It remains to estimate the Euclidean norm on the right-hand side.

\paragraph*{Testing against a Gaussian vector} In order to apply the linear estimate to $\bm \zeta$, we express the Euclidean norm through a scalar product. Let $\bm g \in \C^I$ be a standard complex Gaussian vector independent of $\pi$. For fixed $\bm v \in \C^I$, unitary invariance yields
\begin{equation*}
\pb{\E_{\bm g} \abs{\scalar{\bm g}{\bm v}}^s}^{1/s} = c_s \norm{\bm v}_2\,, \qquad c_s \deq \pb{\E \abs{\gamma}^s}^{1/s} = \Gamma(1 + s/2)^{1/s} \asymp \sqrt{s}\,,
\end{equation*}
where $\gamma$ is a standard complex Gaussian random variable with $\E \abs{\gamma}^2 = 1$ and $\Gamma(\cdot)$ is the Gamma function. We apply this identity with $\bm v = A_{IJ} \bm \zeta$, integrating first over $\bm g$ with $\bm \zeta$ fixed, which yields
\begin{equation*}
c_s \pb{\E_\pi[\norm{A_{IJ} \bm \zeta}_2^s \cond S]}^{1/s} = \pb{\E_{\pi, \bm g}[\abs{\scalar{\bm g}{A_{IJ} \bm \zeta}}^s \cond S]}^{1/s} \leq C \cal K_y \sqrt{s} \, \pb{\E_{\bm g} \norm{A_{IJ}^* \bm g}_2^s}^{1/s}\,.
\end{equation*}
Here, to obtain the inequality, we instead fixed $\bm g$: since $\scalar{\bm g}{A_{IJ} \bm \zeta} = \scalar{A_{IJ}^* \bm g}{\bm \zeta}$, we can apply \eqref{eq:linear} to $\bm \zeta$ with the test vector $A_{IJ}^* \bm g$. Since $c_s \asymp \sqrt{s}$, dividing by $c_s$ absorbs the factor $\sqrt{s}$ from this second application of the linear estimate. It therefore remains to estimate $\E_{\bm g} \norm{A_{IJ}^* \bm g}_2^s$.

\paragraph*{The two matrix norms} Let $\sigma_k$ be the singular values of $A_{IJ}$. By unitary invariance, $\norm{A_{IJ}^* \bm g}_2^2$ has the same law as $\sum_k \sigma_k^2 \abs{\gamma_k}^2$, where the $\abs{\gamma_k}^2$ are independent exponential random variables with mean one. In particular, whenever $0 \leq \lambda \norm{A_{IJ}}^2 = \lambda \max_k \sigma_k^2 \leq 1/2$,
\begin{equation} \label{eq:expmom}
\log \E_{\bm g} \ee^{\lambda \norm{A_{IJ}^* \bm g}_2^2} = \sum_k - \log (1 - \lambda \sigma_k^2) \leq 2 \lambda \sum_k \sigma_k^2 = 2 \lambda \norm{A_{IJ}}_\HS^2\,.
\end{equation}
As in Step 1, we choose $\lambda$ so that this exponential moment directly bounds the desired power, by setting
\begin{equation*}
\lambda \deq \min \hbb{\frac{1}{2 \norm{A_{IJ}}^2}, \frac{s}{4 \norm{A_{IJ}}_\HS^2}}\,.
\end{equation*}
The first constraint ensures that \eqref{eq:expmom} is applicable, and the second one bounds the exponential moment by $\ee^{s/2}$. Using $t^{s/2} \leq (s / (2 \ee))^{s/2} \ee^t$ with $t = \lambda \norm{A_{IJ}^* \bm g}_2^2$, we obtain
\begin{equation*}
\pb{\E_{\bm g} \norm{A_{IJ}^* \bm g}_2^s}^{2/s} \leq \frac{s}{2 \lambda} = \max \hb{s \norm{A_{IJ}}^2, \, 2 \norm{A_{IJ}}_\HS^2}\,,
\end{equation*}
and thus, uniformly in $S$,
\begin{equation*}
\norm{\scalar{\bm \xi}{A_{IJ} \bm \zeta}}_{s | S} \leq C \cal K_x \cal K_y \pb{\sqrt{s} \, \norm{A_{IJ}}_\HS + s \norm{A_{IJ}}}\,.
\end{equation*}

Averaging the $s$-th power over $S$ and adding the three terms containing block averages from Step 2, we obtain the same bound for $\norm{F_{I,J}}_s$. Since $\norm{A_{IJ}}_\HS \leq \norm{A}_\HS$ and $\norm{A_{IJ}} \leq \norm{A}$, the random split from Step 2 yields the required estimate for $F_{\r{off}} - \E_\pi F_{\r{off}}$. Adding the estimate of the diagonal part from Step 1, we conclude that
\begin{equation*}
\norm{F - \E_\pi F}_s \leq C \cal K_x \cal K_y \pb{\sqrt{s} \, \norm{A}_\HS + s \norm{A}}\,,
\end{equation*}
which is \eqref{eq:perm}.
\end{proof}

\begin{definition}\label{def:stoch_dom}
For $Y \geq 0$, we write $X \prec Y$ if, for every $\epsilon, D > 0$ and all sufficiently large $N$,
\begin{equation*}
\P \pb{\abs{X} > N^\epsilon Y} \leq N^{-D}\,.
\end{equation*}
\end{definition}

\begin{remark}[A simplified ETH criterion]
Under Assumption \ref{ass:invariant}, the coordinate directions and the constant vector $\bm e$ are sufficient for ETH in the sense of $\prec$. More precisely, for every deterministic $A$,
\begin{equation} \label{eq:weak}
\left.
\begin{aligned}
\max_{i \in \cal I} \norm{\bm u_i}_\infty &\prec N^{-1/2}\,,
\\
\max_{i \in \cal I} \abs{\scalar{\bm e}{\bm u_i}} &\prec N^{-1/2}
\end{aligned}
\right\}
\quad \Longrightarrow \quad \max_{i,j \in \cal I} \absb{\scalar{\bm u_i}{A \bm u_j} - \delta_{ij} \ang{A}} \prec \frac{\norm{\Ac}_\HS}{N}\,.
\end{equation}
Indeed, fix $\rho > 0$. With probability $1 - O(N^{-D})$, $\sqrt{N} \max_{i \in \cal I} \norm{\bm u_i}_\infty \leq N^\rho$, so that \eqref{eq:tails} holds with $\nu = N^\rho$. The second assumption in \eqref{eq:weak} yields \eqref{eq:iso} for $\bm w = \bm e$ with the same $\nu$. These are the two delocalization bounds used in the proof of \eqref{eq:eth}. Since $\norm{\Ac} \leq \norm{\Ac}_\HS$, the resulting bound is $C N^{2 \rho} (\log N) \norm{\Ac}_\HS / N$. Since $\rho$ can be chosen arbitrarily small, we obtain \eqref{eq:weak}.
\end{remark}

\section{ETH for random graphs} \label{sec:graphs}

In this section we apply Theorem \ref{thm:ETH} (and its proof) to the adjacency matrices of Erd\H{o}s--Rényi graphs and of random regular graphs. For any simple graph $\bb G$ on the vertex set $[N]$, we denote its adjacency matrix by $\cal A_{\bb G}$. The laws of both random graph models are invariant under relabelling of the vertices. We always choose real eigenvectors, and in the presence of degenerate eigenvalues we choose them such that Assumption \ref{ass:invariant} holds, as explained after its statement.

\subsection{Erd\H{o}s--Rényi graphs}

Let $\bb G \equiv \bb G(N,p)$ be the Erd\H{o}s--Rényi graph on $N$ vertices with edge probability $p \equiv p(N)$. Define the normalized adjacency matrix $H \deq \cal A_{\bb G} / \sqrt{Np(1-p)}$. In the bulk of the spectrum, the sharp isotropic delocalization from \cite[Theorem 1.1]{HK} yields optimal ETH.

\begin{corollary}[ETH for Erd\H{o}s--Rényi graphs] \label{cor:er}
\leavevmode
\begin{enumerate}[label=(\roman*)]
\item \label{itm:er_bulk}
\emph{Optimal ETH in the bulk.} For any fixed $\kappa > 0$ and $D > 0$ there exists a constant $C \equiv C(D,\kappa) > 0$ such that the following holds. Suppose that $C (\log N)^2 \leq Np \leq N^{1-\kappa}$, and define the set of bulk eigenvectors $\cal I \deq \h{i \in [N] \col \abs{\lambda_i} \leq 2 - \kappa}$. Then, for any deterministic $A \in \C^{N \times N}$, we have
\begin{equation} \label{eq:erbulk}
\max_{i,j \in \cal I} \absb{\scalar{\bm u_i}{A \bm u_j} - \delta_{ij} \ang{A}} \leq \frac{C}{N} \pB{\sqrt{\log N} \, \norm{\Ac}_\HS + (\log N) \norm{\Ac}}
\end{equation}
with probability at least $1 - N^{-D}$.
\item \label{itm:er_all}
\emph{ETH for all nontrivial eigenvectors.} Suppose that $N^\kappa \leq Np \leq N/2$ for some fixed $\kappa > 0$. Then, uniformly in all deterministic $A \in \C^{N \times N}$,
\begin{equation} \label{eq:eredge}
\max_{i,j \geq 2} \absb{\scalar{\bm u_i}{A \bm u_j} - \delta_{ij} \ang{A}} \prec \frac{\norm{\Ac}_\HS}{N}\,.
\end{equation}
\end{enumerate}
\end{corollary}

\begin{proof}
We begin with \ref{itm:er_bulk}. By \cite[Theorem 1.1]{HK} with $D$ replaced by $D + 4$ and a union bound over the eigenvectors, there exists a constant $C \equiv C(D,\kappa)$ such that, if $C (\log N)^2 \leq Np \leq N^{1 - \kappa}$, then for any deterministic unit vector $\bm w \in \C^N$ we have
\begin{equation*}
\max_{i \in \cal I} \abs{\scalar{\bm w}{\bm u_i}} \leq C \sqrt{\frac{\log N}{N}}
\end{equation*}
with probability at least $1 - N^{-D-2}$. (The result of \cite{HK} is stated for $\bm w \in \R^N$; for $\bm w \in \C^N$ we apply it to the real and imaginary parts of $\bm w$.) Hence, the claim follows from Theorem \ref{thm:ETH} with $\nu = 1$ and $K = C$.

For \ref{itm:er_all}, we use that, by \cite[Definition 1.1 and Corollary 1.5]{HHCW}\footnote{To match the normalization of \cite{HHCW}, set $W \deq \theta (\cal A_{\bb G} - \E \cal A_{\bb G})$ with $\theta \deq (Np (1-p))^{-1/2}$. Then $H + \theta p = W + \sqrt{\frac{Np}{1 - p}} \, \bm e \bm e^*$. The shift by $\theta p$ does not change the eigenvectors, the sparsity parameter is $\sqrt{Np}$, and the definition in \cite{HHCW} permits a vanishing diagonal.}, uniformly in all deterministic unit vectors $\bm w$,
\begin{equation} \label{eq:er_input}
\max_{i \geq 2} \abs{\scalar{\bm w}{\bm u_i}} \prec N^{-1/2}\,.
\end{equation}
Hence, the assumption \eqref{eq:iso} holds for $\cal I = \{2, \dots, N\}$, $K = 1$, and $\nu = N^\epsilon$, for any fixed $D, \epsilon > 0$ and large enough $N$. Since $\norm{\Ac} \leq \norm{\Ac}_\HS$, the claim follows from Theorem \ref{thm:ETH}.
\end{proof}

\subsection{Random regular graphs} \label{sec:regular}
Let $\bb G$ be uniformly distributed on the set of simple $d$-regular graphs on $N$ vertices, where $d \equiv d(N)$ and $Nd$ is even. We denote by $\lambda_1 \geq \cdots \geq \lambda_N$ the eigenvalues of $\cal A_{\bb G}$ and by $\bm u_1, \dots, \bm u_N \in \R^N$ the associated orthonormal eigenvectors. We take $\bm u_1 = \bm e$ and choose real orthonormal eigenvectors in $\bm e^\perp$ as in Assumption \ref{ass:invariant}.

\begin{corollary}[Regular graphs of growing degree] \label{cor:regular}
Let $A \in \C^{N \times N}$ be deterministic.
\begin{itemize}
\item[(i)] If $\min\{d, N-1-d\} \gg (\log N)^4 / (\log \log N)^2$, then
\begin{equation} \label{eq:rrg}
\max_{i,j \geq 2} \absb{\scalar{\bm u_i}{A \bm u_j} - \delta_{ij} \ang{A}} \prec \frac{\norm{\Ac}_\HS}{N}\,.
\end{equation}
\item[(ii)] Suppose that, for some $\xi = \xi_N > 1$,
\begin{equation} \label{eq:bkyregime}
\xi \log \xi \gg (\log N)^2\,, \qquad \xi^2 \ll d \ll (N/\xi)^{2/3}\,.
\end{equation}
Then for every $D > 0$ there exists $C > 0$ such that, with probability at least $1 - N^{-D}$,
\begin{equation} \label{eq:capmatrix}
\max_{i,j \geq 2} \absb{\scalar{\bm u_i}{A \bm u_j} - \delta_{ij} \ang{A}} \leq \frac{C \xi^2}{N} \pb{\sqrt{\log N} \, \norm{\Ac}_\HS + (\log N) \norm{\Ac}}\,.
\end{equation}
If $A$ is diagonal, then \eqref{eq:capmatrix} can be improved to
\begin{equation} \label{eq:capdiag}
\max_{i,j \geq 2} \absb{\scalar{\bm u_i}{A \bm u_j} - \delta_{ij} \ang{A}} \leq \frac{C}{N} \pb{\xi \sqrt{\log N} \, \norm{\Ac}_\HS + \xi^2 (\log N) \norm{\Ac}}\,.
\end{equation}
\end{itemize}
\end{corollary}
\begin{proof}
Under the assumption \eqref{eq:bkyregime}, the best available delocalization bound is \cite[Theorem 1.1 and Corollary 1.2]{BKY}, which reads
\begin{equation} \label{eq:bkycap}
\max_i \sqrt{N} \, \norm{\bm u_i}_\infty \leq C \xi \qquad \text{with probability at least } 1 - \ee^{-\xi \log \xi}\,.
\end{equation}

We first prove (i). Taking the complement of the graph replaces $\cal A_{\bb G}$ by $-I - \cal A_{\bb G}$ on $\bm e^\perp$, so that we may assume that $d \leq N/2$. If $d \leq N^{1/3}$, we choose
\begin{equation*}
(\log N)^2 / \log \log N \ll \xi \ll \min \hb{\sqrt{d}, (\log N)^2}\,.
\end{equation*}
Then \eqref{eq:bkyregime} holds, and \eqref{eq:bkycap} yields $\max_i \norm{\bm u_i}_\infty \prec N^{-1/2}$. For $N^{1/3} \leq d \leq N/2$, the same $\prec$-estimate was proved in \cite[Corollary 1.4]{HeDense}. In both cases, \eqref{eq:rrg} follows from \eqref{eq:weak}.

Next, we prove \eqref{eq:capmatrix}. We fix two eigenvectors satisfying \eqref{eq:bkycap}. The vectors $\sqrt{N} \, \bm u_i$, $i \geq 2$, are orthogonal to $\bm e$ and have empirical subgaussian scale at most $C \xi$. We apply Lemma \ref{lem:perm} to these vectors and $\Ac$, divide by $N$, and use \eqref{eq:flat} to bound the mean over the permutations by $\norm{\Ac} / (N-1)$. Choosing $s = (D+4) \log N$ and applying Markov's inequality at $\ee$ times the $L^s$-bound, we find that the failure probability is at most $\ee^{-s}$ per pair of eigenvectors. Since $N^2 \ee^{-s} + \ee^{-\xi \log \xi} \leq N^{-D}$, a union bound and the invariance under relabelling yield \eqref{eq:capmatrix}.

It remains to prove the improved estimate \eqref{eq:capdiag} for diagonal $A$. To that end, we replace \eqref{eq:bern} by an estimate that retains the variance of $\bm z$. Let $\bm z \perp \bm e$ be deterministic, and set $\sigma^2 \deq N^{-1} \sum_a \abs{z_a}^2$ and $M_0 \deq \norm{\bm z}_\infty$. We claim that, for a uniform permutation matrix $P$, any deterministic $\bm h$, and $s \geq 2$, we have
\begin{equation} \label{eq:varbern}
\norm{\scalar{\bm h}{P \bm z}}_s \leq C \pb{\sigma \sqrt{s} \, \norm{\bm h}_2 + M_0 s \, \norm{\bm h}_\infty}\,.
\end{equation}
For real $\bm h, \bm z$, we apply \cite[Theorem 17.2.1]{Albert} to $a_{ij} \deq h_i z_j$. The permuted sum has mean zero, and its two parameters are $N^{-1} \sum_{i,j} a_{ij}^2 = \sigma^2 \norm{\bm h}_2^2$ and $\max_{i,j} \abs{a_{ij}} = M_0 \norm{\bm h}_\infty$. Integrating the tail yields \eqref{eq:varbern}. The complex case follows as in the proof of \eqref{eq:bern}.

We now choose $z_a \deq N \ol{u_i(a)} u_j(a) - \delta_{ij}$. By orthonormality, $\bm z \perp \bm e$, and \eqref{eq:bkycap} yields
\begin{equation*}
M_0 \leq C \xi^2\,, \qquad \sigma^2 \leq N \sum_a \abs{u_i(a)}^2 \abs{u_j(a)}^2 \leq N \norm{\bm u_i}_\infty^2 \leq C \xi^2\,.
\end{equation*}
Since $\Ac$ is diagonal and traceless, its relabelled matrix element is exactly $N^{-1} \sum_a \Ac_{aa} z_{\pi(a)}$. Hence, \eqref{eq:capdiag} follows from \eqref{eq:varbern} and the same union bound as above.
\end{proof}

\subsection{Random regular graphs of fixed degree} \label{subsec:fixed}

Let $\bb G$ be the random $d$-regular graph from Section \ref{sec:regular} with fixed degree $d \geq 3$. In this case, we obtain ETH in the bulk of the spectrum, outside of an event of polynomially small probability. Fix $\kappa > 0$ and define the set of bulk eigenvectors
\begin{equation} \label{eq:fixed_I}
\cal I \deq \hb{i \in [N] \col \abs{\lambda_i} \leq 2 \sqrt{d-1} - \kappa}\,.
\end{equation}
We use the following two results on the bulk eigenvectors. There exist constants $C, c > 0$, depending on $d$ and $\kappa$, such that, with probability at least $1 - C N^{-c}$,
\begin{equation} \label{eq:fixed_input}
\max_{i \in \cal I} \sqrt{N} \, \norm{\bm u_i}_\infty \leq M \deq (\log N)^C\,, \qquad \max_{i \in \cal I} N \sum_a \abs{u_i(a)}^4 \leq 4\,.
\end{equation}
The first estimate was proved in \cite[Theorem 1.4 and Proposition 2.1]{HY}, and the second one in \cite[Theorem 1.2]{HHW}, which implies that the left-hand side is $3 + o(1)$.

\begin{proposition}[Bulk ETH for random regular graphs of fixed degree] \label{prop:fixed}
For any fixed $d \geq 3$ and $\kappa > 0$ there exist constants $C, c > 0$ such that, for any deterministic $A \in \C^{N \times N}$, we have
\begin{equation} \label{eq:fourth}
\max_{i,j \in \cal I} \absb{\scalar{\bm u_i}{A \bm u_j} - \delta_{ij} \ang{A}} \leq \frac{C}{N} \pB{\sqrt{\log N} \, \norm{\Ac}_\HS + M^2 (\log N)^2 \, \norm{\Ac}}
\end{equation}
with probability at least $1 - C N^{-c}$, where $M$ was defined in \eqref{eq:fixed_input}.
\end{proposition}
\begin{proof}
We follow the proof of Lemma \ref{lem:perm}, which underlies the proof of Theorem \ref{thm:ETH}, and estimate the diagonal and off-diagonal contributions separately. We only outline the changes needed to take advantage of the variance bound \eqref{eq:varbern}. On the event that the two bounds in \eqref{eq:fixed_input} hold, we fix $i,j \in \cal I$, set $\bm x \deq \sqrt{N} \, \bm u_i$ and $\bm y \deq \sqrt{N} \, \bm u_j$, and choose $s = (D+4) \log N$ with $D > c$.

As in Step 1, the diagonal contribution is the permuted sum $\sum_a \Ac_{aa} z_{\pi(a)}$, where $z_a \deq \ol{x_a} y_a - \delta_{ij}$. By the bound on the fourth moment and the Cauchy--Schwarz inequality, the empirical variance of $\bm z$ satisfies $\sigma^2 = N^{-1} \sum_a \abs{z_a}^2 \leq 4$. Since $\norm{\bm z}_\infty \leq 2 M^2$, we deduce from \eqref{eq:varbern} that the $L^s$-norm of this sum is bounded by $C (\sqrt{s} \, \norm{\Ac}_\HS + M^2 s \norm{\Ac})$.

For the off-diagonal contribution, we use the notation of Steps 2 and 3 with $A$ replaced by $\Ac$. The three terms containing block averages in \eqref{eq:cross} were already estimated in Step 2, and are bounded by $C M^2 s \norm{\Ac}$ in $L^s$. It remains to estimate the bilinear term $\scalar{\bm \xi}{\Ac_{IJ} \bm \zeta}$. Conditionally on $S = \pi(I)$, the two centred block vectors are independent and their entries are bounded by $2M$. Each of them has empirical variance at most $3$, since it is obtained by centring a block of at least $N/3$ coordinates of a vector with squared norm $N$.

In order to apply \eqref{eq:varbern} to $\bm \xi$ with $\bm \zeta$ fixed, we require two estimates on the test vector $\Ac_{IJ} \bm \zeta$, namely
\begin{equation*}
\normb{\norm{\Ac_{IJ} \bm \zeta}_2}_{s | S} \leq C \pb{\norm{\Ac}_\HS + M s \norm{\Ac}}\,, \qquad \normb{\norm{\Ac_{IJ} \bm \zeta}_\infty}_{s | S} \leq C M s \norm{\Ac}\,.
\end{equation*}
For the Euclidean norm, we repeat the Gaussian test from Step 3. After division by $c_s \asymp \sqrt{s}$, the additional term from \eqref{eq:varbern} is $C M \sqrt{s} \, \normb{\norm{(\Ac_{IJ})^* \bm g}_\infty}_s \leq C M s \norm{\Ac}$. For the maximum norm, we apply \eqref{eq:varbern} to each row and use that $N^{1/s} = O(1)$. Multiplying the two bounds by $C \sqrt{s}$ and $C M s$, respectively, we obtain
\begin{equation*}
\norm{\scalar{\bm \xi}{\Ac_{IJ} \bm \zeta}}_{s | S} \leq C \pb{\sqrt{s} \, \norm{\Ac}_\HS + M^2 s^2 \norm{\Ac}}
\end{equation*}
uniformly in $S$. After division by $N$, \eqref{eq:fourth} follows from the estimate \eqref{eq:flat} of the mean over the permutations and the same union bound as in the proof of Corollary \ref{cor:regular} (ii). We leave the details to the reader.
\end{proof}

Finally, we note that the polynomial exceptional probability $C N^{-c}$ is already relevant for delocalization. In fact, one can show\footnote{Start with a nonsingular $d$-regular graph on the other $N-2$ labels that contains a $d$-cycle. A positive fraction of graphs have these properties, by \cite[Theorem 2.5]{Wormald} and \cite[Theorem 1.3 and Remark 1.5]{HInv}. Delete the edges of the cycle and join each vertex of the cycle to both $1$ and $2$. The old adjacency matrix padded by two zeros has a two-dimensional kernel, and the change has rank at most $d+2$. Each output has $O_d(1)$ preimages, since the common neighbours determine the vertices of the cycle. The ratio of the numbers of labelled $d$-regular graphs on $N-2$ and $N$ vertices is of order $N^{-d}$, by \cite[Corollary 2.4]{Wormald}.} that, with probability at least $c_d N^{-d}$, the vertices $1,2$ have the same neighbours and the zero eigenspace has dimension at most $d+4$. The first two columns of $\cal A_{\bb G}$ then agree, so that
\begin{equation} \label{eq:twins}
\bm w \deq \frac{\bm e_1 - \bm e_2}{\sqrt{2}}\,, \qquad \cal A_{\bb G} \bm w = 0\,, \qquad \norm{\bm w}_\infty = \frac{1}{\sqrt{2}}\,.
\end{equation}
This localization is also visible in the chosen eigenbasis: the squared overlaps of $\bm w$ with the zero eigenvectors sum to one, so that at least one of them satisfies $\abs{\scalar{\bm w}{\bm u_i}}^2 \geq 1/(d+4)$.

\subsection{Improvements in the constant direction $\bm e$} \label{sec:constant}

Let $Q = I - \bm e \bm e^*$ and set
\begin{equation*}
\ang{A}_\perp \deq \frac{\tr (QAQ)}{N-1}\,, \qquad A_t \deq (Q + t \, \bm e \bm e^*) (A - \ang{A}_\perp I) (Q + t \, \bm e \bm e^*)\,.
\end{equation*}
For Erd\H{o}s--Rényi graphs, the estimates on the overlaps along $\bm e$ from \cite[Theorem 1.1]{HK} and \cite[Corollary 1.5]{HHCW} allow us to replace the centring $\ang{A}$ in \eqref{eq:erbulk} and \eqref{eq:eredge} by $\ang{A}_\perp$, and to use $A_t$ with $t = (Np)^{-1/2}$ in the norms. For regular graphs, the same refinement holds even with $t = 0$ in \eqref{eq:rrg}, \eqref{eq:capmatrix}, and \eqref{eq:fourth}, since $\bm u_i \perp \bm e$ for all $i \geq 2$.

\appendix

\section{Optimality for GOE} \label{app:goe}

In this appendix we prove the statements on the GOE from Remarks \ref{rem:optimal} and \ref{rem:GOE}, as well as the optimality of Corollary \ref{cor:sets}. Let $\bm u_1, \dots, \bm u_N \in \R^N$ be the eigenvectors of the GOE. We may assume that their signs are chosen independently and uniformly at random, so that the matrix $(\bm u_1, \dots, \bm u_N)$ is uniformly distributed on the orthogonal group. Let $\bm g = (g_1, \dots, g_N) \in \R^N$ be a vector of independent standard Gaussian random variables. Then, for any $i \in [N]$ and any deterministic unit vector $\bm w \in \R^N$,
\begin{equation} \label{eq:haar}
\bm u_i \eqdist \frac{\bm g}{\norm{\bm g}_2}\,, \qquad \pb{\scalar{\bm w}{\bm u_l}}_{l \in [N]} \eqdist \frac{\bm g}{\norm{\bm g}_2}\,.
\end{equation}
As $N \to \infty$, both $\max_l \abs{g_l} / \sqrt{2 \log N}$ and $\norm{\bm g}_2 / \sqrt{N}$ converge to one in probability. By \eqref{eq:haar}, we conclude that
\begin{equation*}
\sqrt{\frac{N}{2 \log N}} \, \max_{l \in [N]} \abs{\scalar{\bm w}{\bm u_l}} \longrightarrow 1
\end{equation*}
in probability, as claimed in Remark \ref{rem:optimal}.

\subsection{Fluctuations of \texorpdfstring{$R_{ii}^{(A)}$}{the normalized overlaps}} \label{sec:GOE_optimality}

Let $A \in \R^{N \times N}$ be deterministic and symmetric with $\Ac \neq 0$, and denote by $a_1, \dots, a_N$ the eigenvalues of $\Ac$. Since $\sum_l a_l = 0$, we deduce from \eqref{eq:haar} and the rotational invariance of $\bm g$ that
\begin{equation} \label{eq:Rii}
R_{ii}^{(A)} \eqdist \frac{N}{\norm{\bm g}_2^2} \, \frac{Z}{\norm{\Ac}_\HS}\,, \qquad Z \deq \sum_l a_l (g_l^2 - 1)\,.
\end{equation}

We begin with the limiting laws from Remark \ref{rem:GOE}. If $A$ is an orthogonal projection of fixed rank $m$, then $N \scalar{\bm u_i}{A \bm u_i} \eqdist N \norm{\bm g}_2^{-2} \sum_{l = 1}^m g_l^2$ converges in distribution to $\chi_m^2$. If $r(\Ac) \to \infty$, then $\max_l \abs{a_l} / \norm{\Ac}_\HS = r(\Ac)^{-1/2} \to 0$. Since the random variables $g_l^2 - 1$ are independent with mean zero, variance two, and finite third absolute moment, the central limit theorem implies that $Z / \norm{\Ac}_\HS$, and hence also $R_{ii}^{(A)}$, converges in distribution to a centred Gaussian random variable with variance two.

Next, we estimate the moments and the quantiles of $R_{ii}^{(A)}$.

\begin{lemma} \label{lem:GOEmoments}
The estimate \eqref{eq:GOEmoments} holds. Moreover, for any $D > 0$ there exists a constant $C \equiv C(D) > 0$ such that, for large enough $N$,
\begin{equation} \label{eq:GOEquantile}
\P \pB{\absb{R_{ii}^{(A)}} > C \tau} \leq N^{-D}\,, \qquad \P \pB{\absb{R_{ii}^{(A)}} > C^{-1} \tau} \geq N^{-D}\,, \qquad \tau \deq \sqrt{\log N} + \frac{\log N}{\sqrt{r(\Ac)}}\,.
\end{equation}
\end{lemma}
\begin{proof}
We first show that
\begin{equation} \label{eq:Zmoments}
\norm{Z}_{s} \asymp \sqrt{s} \, \norm{\Ac}_\HS + s \, \norm{\Ac} \qquad \text{for} \quad s \geq 2\,.
\end{equation}
The upper bound follows from the Hanson--Wright inequality \cite[Theorem 1.1]{RVHW}. For the lower bound, let $\bm g'$ be an independent copy of $\bm g$, and denote by $Z'$ the corresponding copy of $Z$. Since the pairs $(g_l - g_l', g_l + g_l')$ and $\sqrt{2} (g_l, g_l')$ have the same law, we have
\begin{equation*}
Z - Z' = \sum_l a_l (g_l - g_l') (g_l + g_l') \eqdist 2 \sum_l a_l g_l g_l'\,.
\end{equation*}
Conditionally on $\bm g$, the right-hand side is a centred Gaussian random variable with variance $4 \sum_l a_l^2 g_l^2$. Hence,
\begin{equation*}
\norm{Z}_{s} \geq \frac{1}{2} \norm{Z - Z'}_{s} = \norm{g_1}_{s} \, \normBB{\pbb{\sum_l a_l^2 g_l^2}^{1/2}}_{s} \geq c \sqrt{s} \, \max \hB{\norm{\Ac}_\HS, \sqrt{s} \, \norm{\Ac}}\,,
\end{equation*}
where we used that $\norm{g_1}_{s} \asymp \sqrt{s}$, and estimated the last $L^s$-norm from below by the corresponding $L^2$-norm and by the contribution of a single $l$ satisfying $\abs{a_l} = \norm{\Ac}$, respectively. This proves \eqref{eq:Zmoments}.

Since $\norm{\bm g}_2$ and $\bm g / \norm{\bm g}_2$ are independent, \eqref{eq:Rii} yields
\begin{equation*}
\norm{Z}_{s} = \normbb{\frac{\norm{\bm g}_2^2}{N}}_{s} \, \norm{\Ac}_\HS \, \normb{R_{ii}^{(A)}}_{s}\,.
\end{equation*}
By the moment formula for the $\chi_N^2$ distribution, the first factor on the right-hand side is comparable to one for $2 \leq s \leq N$. Hence, \eqref{eq:GOEmoments} follows from \eqref{eq:Zmoments}.

To prove \eqref{eq:GOEquantile}, we abbreviate $R \equiv R_{ii}^{(A)}$ and note that \eqref{eq:GOEmoments} implies $\norm{R}_{2s} \leq C \norm{R}_{s}$ for $2 \leq s \leq N/2$. By Markov's inequality and the Paley--Zygmund inequality, both applied to $\abs{R}^s$, there exists a universal constant $C_1 > 0$ such that
\begin{equation*}
\P \pb{\abs{R} > \ee \norm{R}_{s}} \leq \ee^{-s}\,, \qquad \P \pB{\abs{R} > \tfrac{1}{2} \norm{R}_{s}} \geq (1 - 2^{-s})^2 \, \frac{\norm{R}_{s}^{2s}}{\norm{R}_{2s}^{2s}} \geq \ee^{-C_1 s}\,.
\end{equation*}
Choosing $s = D \log N$ in the first estimate and $s = (D / C_1) \log N$ in the second one, and using \eqref{eq:GOEmoments}, we obtain \eqref{eq:GOEquantile}.
\end{proof}

\subsection{Optimality of Corollary \ref{cor:sets}} \label{sec:optimal_nogaps}

The following result shows that, for $0 < \epsilon \leq 1/2$, a single eigenvector $\bm u_i$ of the GOE, and a single deterministic set $S$ satisfying $1 \leq \abs{S} \leq N/2$, the lower bound $M_i(S) \geq (1 - \epsilon) \abs{S} / N$ can hold with probability at least $1 - N^{-D}$ only if $\abs{S} \geq c \, \epsilon^{-2} \log N$ for some constant $c \equiv c(D) > 0$ and large enough $N$. Hence, the condition on $\abs{S}$ in Corollary \ref{cor:sets} is optimal.

\begin{lemma} \label{lem:GOEset}
There exist universal constants $C, c > 0$ such that, for any $i \in [N]$, $0 < \epsilon \leq 1/2$, and deterministic $S \subset [N]$ satisfying $1 \leq \abs{S} \leq N/2$, we have
\begin{equation} \label{eq:haarlower}
\P \pbb{M_i(S) < (1 - \epsilon) \frac{\abs{S}}{N}} \geq c \, \ee^{-C \epsilon^2 \abs{S}}\,.
\end{equation}
\end{lemma}
\begin{proof}
Abbreviate $m \deq \abs{S}$ and define
\begin{equation*}
X \deq \sum_{a \in S} g_a^2\,, \qquad Y \deq \sum_{a \in S^c} g_a^2\,, \qquad \varrho \deq \frac{1 - \epsilon}{1 + \epsilon}\,.
\end{equation*}
By \eqref{eq:haar} we have $M_i(S) \eqdist \frac{X}{X + Y}$. If $X < \varrho m$ and $Y \geq N - m$, then
\begin{equation*}
\frac{N}{m} \, \frac{X}{X + Y} < \frac{\varrho}{1 - (1 - \varrho) \frac{m}{N}} \leq \frac{2 \varrho}{1 + \varrho} = 1 - \epsilon\,,
\end{equation*}
where we used that $m \leq N/2$. Since $X$ and $Y$ are independent, we conclude that
\begin{equation} \label{eq:XY}
\P \pbb{M_i(S) < (1 - \epsilon) \frac{m}{N}} \geq \P(X < \varrho m) \, \P(Y \geq N - m)\,.
\end{equation}
To estimate the right-hand side of \eqref{eq:XY}, we denote by $f_k$ the density of the $\chi_k^2$ distribution. By Stirling's formula, there exist universal constants $C, c > 0$ such that, for all $k \in \N$ and $1/4 \leq t \leq 2$,
\begin{equation} \label{eq:chi_density}
f_k(k t) \geq \frac{c}{\sqrt{k}} \, \ee^{-C k (t - 1)^2}\,.
\end{equation}
Since $X$ and $Y$ have the laws $\chi_m^2$ and $\chi_{N - m}^2$, respectively, integrating \eqref{eq:chi_density} over the interval $\varrho m - \frac{1}{16} \sqrt{m} \leq k t \leq \varrho m$ with $k = m$ and over the interval $N - m \leq k t \leq N - m + \sqrt{N - m}$ with $k = N - m$ yields
\begin{equation*}
\P(X < \varrho m) \geq c \, \ee^{-C \epsilon^2 m}\,, \qquad \P(Y \geq N - m) \geq c\,.
\end{equation*}
Here, for the first estimate, we used that $1/3 \leq \varrho \leq 1$ and $1 - \varrho \leq 2 \epsilon$. Plugging this into \eqref{eq:XY} yields the claim.
\end{proof}

{\small
\bibliographystyle{amsplain-nodash}
\bibliography{ref}
}

\bigskip

\noindent
Joscha Henheik, University of Oxford (\href{mailto:joscha.henheik@maths.ox.ac.uk}{joscha.henheik@maths.ox.ac.uk})
\\
Antti Knowles, University of Geneva (\href{mailto:antti.knowles@unige.ch}{antti.knowles@unige.ch})

\end{document}